\documentclass[12pt]{article}
\usepackage[top=2.25cm, bottom=2.75cm, left=2.75cm, right=2.75cm]{geometry}
\usepackage{amsfonts,amssymb,amsmath,amsthm, bm}
\usepackage{latexsym}
\usepackage{enumerate}

\usepackage{hyperref}
\usepackage{doi}

\usepackage{mathrsfs}
\usepackage{color}
\usepackage{algorithm}
\usepackage{algpseudocode}
\usepackage{caption,subcaption}
\usepackage{graphicx}
\usepackage[format=hang,margin=10pt]{subcaption}
\usepackage{tikz}
\usetikzlibrary{calc,angles,quotes,patterns,shapes,positioning}
\usepackage{epstopdf}
\usepackage{comment}
\usepackage[normalem]{ulem}

\newtheorem{ass}{Assumption}[section]
\newtheorem{lemma}[ass]{Lemma}

\newtheorem{corollary}[ass]{Corollary}
\newtheorem{example}[ass]{Example}
\newtheorem{definition}[ass]{Definition}
\newtheorem{theorem}[ass]{Theorem}
\newtheorem{remark}[ass]{Remark}

\newcommand{\R}{\mathbb{R}}
\newcommand{\N}{\mathbb{N}}

\newcommand{\T}{\Theta}
\newcommand{\bT}{\overline{\Theta}}

\newcommand{\leqe}{\leq_e}

\usepackage{color}
\usepackage[]{todonotes}
\newcommand{\todog}[1]{\todo[inline,color=green!10]{#1}}

\DeclareMathOperator{\Int}{int}

\DeclareMathOperator{\conv}{conv}

\DeclareMathOperator*{\argmin}{arg\,min}

\title{A Multiobjective Optimization Perspective on Equitability}
\author{Gabriele Eichfelder\thanks{Institute of Mathematics, Technische Universität Ilmenau, Po 10 05 65, 98684 Ilmenau, Germany,
{\texttt{gabriele.eichfelder@tu-ilmenau.de}}, 
ORCID ID: 0000-0002-1938-6316}, \refstepcounter{footnote} 
Özlem Karsu\thanks{Bilkent University, Department of Industrial Engineering, 06800 Ankara, T\"urkiye,
{\texttt{ozlemkarsu@bilkent.edu.tr}}, 
ORCID ID:0000-0002-9926-2021}  
\ and Firdevs Ulus\thanks{Bilkent University, Department of Industrial Engineering, 06800 Ankara, T\"urkiye,
{\texttt{firdevs@bilkent.edu.tr}}, ORCID ID: 0000-0002-0532-9927}}
\date{\today}
\begin{document}

\maketitle

\begin{abstract}
Equitability is an important concept in multiobjective optimization when objective functions represent comparable outcomes across different entities, and fairness as well as  impartiality should be taken into account. Equitability has so far mainly been studied in the decision-making literature, often in linear or discrete settings. With this manuscript, we approach the topic from the perspective of general multiobjective optimization using analytical tools and concepts. Based on an ordering relation defined by using the cumulative ordering map, our first main contribution is to establish a systematic mathematical foundation for equitable multiobjective optimization. By doing so we hope to make its concepts and properties more accessible to the multiobjective optimization community. Our second main contribution concerns scalarization techniques. We investigate existing approaches and discuss their limitations and propose new scalarizations that directly address equitable efficiency without requiring multiobjective reformulations. In particular, we develop a two-step scalarization that provides both necessary and sufficient conditions for equitable efficiency.

\medskip


\medskip
\end{abstract}

\section{Introduction}

Multiobjective optimization concerns the simultaneous minimization of several competing objective functions $f_i \colon \mathbb{R}^n \to \mathbb{R}$, $i \in \{1, \dots, p\}$, over a non-empty feasible set $S \subseteq \mathbb{R}^n$. Because a single point in $S$ rarely minimizes all functions simultaneously, solution concepts rely on trade-offs. The standard notion of optimality is \emph{efficiency} (or Pareto or Edgeworth-Pareto optimality): a feasible point $\bar{x} \in S$ is efficient if there exists no $x \in S$ such that $f_i(x) \le f_i(\bar{x})$ for all $i \in \{1, \dots, p\}$, with strict inequality holding for at least one index. Equivalently, a point is efficient if no objective value can be improved without degrading at least one other objective.

Many real-world systems are driven by fairness and equitability concerns, motivating optimization frameworks that explicitly integrate equity into decision models \cite{xinying2023guide}. These applications cover a broad spectrum, including healthcare management (e.g., fair chemotherapy scheduling \cite{Gul2026} and personal protective equipment allocation \cite{DONMEZ2022}), air traffic management \cite{gao2024noise}, vehicle sharing systems \cite{elmachtoub2026fair}, humanitarian logistics \cite{ALEM2022}, and energy systems planning \cite{AKBAS2026}. One way to address this is to formulate the problem as a multiobjective optimization model, treating the impact of decisions on each entity as a separate objective function and identifying the resulting Pareto optimal solutions.

However, a Pareto optimal solution may improve one objective only by severely deteriorating another. When objectives represent comparable entities, such as corporate divisions sharing costs or individuals receiving allocated resources, such extreme trade-offs are often unacceptable due to perceived unfairness. In these cases, a balanced decision $x^1 \in S$ with outcome $(f_1(x^1), f_2(x^1)) = (2,2)$ is preferred to an unbalanced decision $x^2 \in S$ with $(f_1(x^2), f_2(x^2)) = (3,1)$. Furthermore, if the decision-maker acts impartially, viewing all entities as equal, the identity of the specific function achieving a particular value is irrelevant; only the resulting distribution of values matters. Consequently, a decision $x^3 \in S$ yielding $(f_1(x^3), f_2(x^3)) = (1,3)$ is considered equally desirable to $x^2$, as both generate the exact same set of outcomes up to a reordering. Incorporating fairness and impartiality into the underlying preference relation in the image space $\R^p$ yields a stronger optimality concept that filters out undesirable Pareto optimal solutions, leaving a smaller, more balanced subset for the decision-maker to choose from.

This preference structure is formalized in the decision-making literature under the concept of \emph{equitability}. Equitability is characterized by five core axioms on the preference relation: reflexivity, transitivity, strict monotonicity, impartiality, and the Pigou--Dalton principle of transfers. In this paper, rather than taking the axiomatic approach, we adopt a continuous optimization perspective and analyze the topic strictly analytically. Specifically, we directly study the binary relation induced by the cumulative ordering map: a prominent relation in equitable decision making that satisfies these five properties. 

Only a few works share a similar analytical orientation to our work when discussing equitability. Baatar and Wiecek~\cite{Baatar} partition the objective space $\mathbb{R}^p$ into sectors  (non-pointed cones) using permutation matrices to express the binary relation and propose a scalarization model that recovers a subset of equitably efficient solutions. Mut and Wiecek~\cite{MUT2011} extended this framework to generalized equitable preferences by modifying the equitable polyhedral cone itself and replacing the underlying Pareto cone with permutation-invariant polyhedral cones. Recently \cite{Kaliszewski2026} discussed incorporating balance of attribute values into the underlying preference model and proposed aggregation functions which, under specific parameter settings, satisfy fairness and impartiality.  

Unlike the traditional axiomatic literature on equitability~\cite{kostreva1999linear, kostreva2004equitable}, which primarily develops results by reasoning directly from axiomatic conditions, our framework focuses on the analytical structure of the binary relation itself, establishing its core properties through rigorous mathematical proofs. Specifically, we establish fundamental properties of the cumulative ordering map and its associated binary relation, deriving explicit, direct representations of the sets of dominated and dominating vectors. By making these structural properties transparent and actionable, we provide the multiobjective optimization community with a clear mathematical baseline to facilitate further theoretical and algorithmic research in equitable optimization. Furthermore, we revisit the solution approaches from the literature, which predominantly rely on finding efficient solutions to multiobjective reformulations or employing two-step scalarizations~\cite{Baatar}. We analyze the structural strengths and limitations of the existing scalarizations, and propose new scalarization techniques that bypass multiobjective reformulations, while resolving the limitations of existing two-step approaches.

In Section 2, we introduce the equitable ordering relation, study its properties, and characterize the sets of dominating and dominated vectors. In Section 3, we introduce equitable and weak equitable efficiency and investigate properties of the corresponding multiobjective optimization problems. We continue by first discussing an equivalent multiobjective reformulation based on linear programming representations of the cumulative ordering map in Section 4, before we analyze scalarization approaches in Section 5. 
We propose a new two-step scalarization, discuss different representations of the resulting constraints, and study direct Pascoletti-Serafini scalarizations.

 \section{Binary Relations in the Context of Equitability}

This section introduces the binary relation framework employed throughout the paper. After introducing the binary relation, which is based on an ordering and a cumulative ordering map, we examine key properties of these maps and give characterizations of the dominating and dominated sets of a given vector.  Finally, we discuss the principle of transfers and impartiality, which are key concepts of equitability.  

Throughout this work, we make use of the following notation. Let $p\in \N$ be the number of entities or users. We set $[p]:=\{1,\ldots,p\}$ and we define the set of all permutations of $[p]$ by $\Pi_p$. For vectors $y,z \in \R^p$, we write 
$y \leq z$ if and only if $y_i \leq z_i$ for all $i\in[p]$. Similarly,  $y < z$ holds if and only if $y_i  < z_i$ for all $i\in[p]$. We write $y\lneq z$ if $y\leq z$ and $y\neq z$.  We denote the nonnegative ordering cone in $\R^p$ by $\R^p_+ :=\{y \in \R^p \mid \forall i \in [p]: y_i \geq 0\}$. With $e\in\R^p$ we denote the all-ones-vector.

\subsection{Binary Relation}

In the following, we define  two vector-valued maps, which often appear in the literature on equitability, see for instance \cite{kostreva1999linear}, while also being documented in majorization theory, see \cite{marshall2011inequalities}.

\begin{definition}\label{def:maps_S}
We define the following functions:
\begin{itemize}
    \item[(a)]
    The ordering map $\T\colon\R^p\to\R^p$ is defined for  $y\in\R^p$ by $\T(y)=z$ with 
    $z_1\geq z_2\geq \ldots\geq z_p$  such that there exists a permutation $\pi\in \Pi_p$ with $z_i=y_{\pi(i)}$ for all $i\in[p]$, i.e., this map   sorts the entries of the vector $y$ in decreasing order.
    \item[(b)] The cumulative ordering map $\bT\colon\R^p\to\R^p$ is defined for  $y\in\R^p$ by $\bT_{\ell}(y):=\sum_{i=1}^{\ell}\T_i(y)$ for all ${\ell}\in[p]$.
\end{itemize}
\end{definition}

To illustrate the notation from Definition \ref{def:maps_S}, observe that for  $y=(4,5)^\top$ we have  $\T(y)=(5,4)^\top$ and $\bT(y)=(5,9)^\top$. Moreover, note that the permutation $\pi$ in the definition above does not have to be unique, which is obvious by looking, for instance, at the vector $y=(1,2,2)^\top$ (cf.\ \cite[Remark 2.1]{BA_St}). The components of the vector  $\bT(y)$ equal the largest, the sum of the two largest, the sum of the three largest entries, and so on,  of $y$, cf.\ \cite{Shukla}. In the book  \cite{marshall2011inequalities}, to which we will refer later in some proofs, the authors use a different notation. They write $y_{[i]}:=\T_i(y)$ for $i\in [p]$ and any $y\in\R^p$ (see \cite[xxvi]{marshall2011inequalities}). We will not use this notation, but just state it here for easing the use of this important reference for the reader. Note that for a vector $y\in \R^p$, the component ${\bT}_p(y)$ equals the sum of all entries of $y$, i.e., 
 ${\bT}_p(y)=\sum_{i=1}^p y_i$. Moreover, ${\bT}_1(y)=\max_{i\in[p]}y_i$.

 Now we can define a binary relation on the space $\R^p$:
\begin{definition}\label{def:relations}
We call the binary relation on $\R^p\times \R^p$  defined for any $y,z\in \R^p$ by
\[y\leqe z\ :\Leftrightarrow\ \bT(y)\leq \bT(z)\]
the equitable ordering relation. 
\end{definition}

We will show in Lemma \ref{lemma_basics_for_leqe} that the binary relation $\leqe$ is reflexive, transitive, and compatible with positive scalar multiplication. However, it is in general not compatible with addition as the next example shows:
\begin{example}\label{ex:add}
Let $y=(0,2)^\top$, $z=(1,1)^\top$, and $w=(2,-1)^\top$. Then $\bT(z)=(1,2)^\top\lneq (2,2)^\top=\bT(y)$, but $\bT(y+w)=(2,3)^\top\lneq (3,3)^\top=\bT(z+w)$.
\end{example}
In general, the binary relation $\leqe$  is also not antisymmetric, but we do have the following equivalence-class-type result, which follows directly from the definition and as the componentwise relation $\leq$ is antisymmetric: 
\begin{lemma}\label{lemma:equivalence_class}
Let $y,z\in \R^p$. Then $y\leqe z$  and $z\leqe y$ if and only if  $\bT(y)=\bT(z).$
\end{lemma}

We define the set of equitably equivalent vectors to a vector $y\in\R^p$ by 
\begin{equation}\label{eq:barthetaequal}
E(y):=\{z\in\R^p \mid    y\leqe z\ \wedge\  z \leqe y\}.
\end{equation}
By Lemma \ref{lemma:equivalence_class} we   get 
\begin{equation}\label{eq:barthetaequalb}
E(y)=\{z\in\R^p \mid    \bT(y)=\bT(z)\}.\end{equation}
Note that for any two vectors $y,z\in\R^p$ we have 
 $y \in E(z)$ if and only if $z \in E(y)$. 
Moreover, we have that for two vectors $y,z\in\R^p$
it holds  $\bT(y)=\bT(z)$ if and only if  $\T(y)=\T(z)$. For a formal statement see Lemma \ref{lemma:monotonicity_theta}(a).  We can make use of that fact for a further reformulation of $E(y)$:  
\begin{equation}\label{eq:thetaequal}E(y)=\{z\in\R^p \mid  \T(z)=\T(y)  \}.\end{equation}
Thereby $\T(y)=\T(z)$ holds if and only if $y$ is a permutation of $z$. 
Thus we derive another representation of the set $E(y)$: 
\begin{equation}\label{eq:modPi}
E(y)=\{z\in\R^p \mid  \exists \pi\in \Pi_p : \ \forall i\in [p]\  : \  z_i=y_{\pi(i)}   \}.
\end{equation}

Using this equivalence set, we  define a relation according  to the following. We define for any $y,z\in\R^p$
\begin{equation}\label{eq:lessnotequal}
 y\lneq_e z\ :\Leftrightarrow\ y\leqe z\ ,\ \ y\not\in E(z) . 
\end{equation}
Note that this is equivalent to 
$y \lneq_e z$ if and only if  $\bT(y) \lneq \bT(z)$.
We also define a strict binary relation as follows:
\[y <_e z\ :\Leftrightarrow\ \bT(y) < \bT(z).\]

\subsection{Properties of the (Cumulative) Ordering  Map}
The following lemma collects some immediate properties of the functions $\T$ and $\bT$.
\begin{lemma} \label{lemma:properties_theta}
Let $\T\colon\R^p\to\R^p$ and $\bT\colon\R^p\to\R^p$  be defined as  in Definition \ref{def:maps_S}. Then the following properties hold:
\begin{enumerate}[(a)]
\item The function $\bT_p\colon\R^p\to\R$ is a  linear function. 
\item The functions $\bT_i$, $i\in[p]$ and $\T_1$ are convex, whereas the functions $\T_i$, $i\in [p]\setminus \{1\}$ are not convex in general.  
\item The functions $\T$ and $\bT$ are positively homogeneous, i.e., it holds $\T(\alpha y) =\alpha \T(y)$ and $\bT(\alpha y) =\alpha \bT(y)$ for $\alpha\geq 0$.
\end{enumerate}
\end{lemma}

\begin{proof}
  \begin{enumerate}[(a)]
\item $\bT_{p}(y)=\sum_{i=1}^{p}\T_i(y) = \sum_{i=1}^{p}y_i$ is clearly a linear function of $y\in \R^p$.
\item For each $j \in [p],\ \bT_j\colon  \R^p\to \R$ is a convex function, see \cite[Example 3.6]{boyd2004convex}. This can be seen by noting that 
\begin{equation}\label{eq:Phibarasmaxsum} \bT_j(y) = \max_{I\subseteq[p], |I|=j} \sum_{i\in I} y_i, \quad j\in[p].
\end{equation}
Since it is the
pointwise maximum of a finite number of  linear functions, it is convex.  Note that $\T_1 = \bT_1$, hence $\T_1$ is also a convex function. A counterexample for the convexity of $\T_i$ for $i \in [p]\setminus \{1\}$ 
can be provided as follows: Consider $y=(6,8,9){^\top}$ and $z=(9,1,6){^\top}$. We have
$\T_2(0.5 y + 0.5 z) = 7.5 \nleq 0.5 \T_2(y) + 0.5 \T_2(z)=7$ and $\T_3(0.5 y + 0.5 z) = 4.5 \nleq 0.5 \T_3(y) + 0.5 \T_3(z)=3.5$. 
\item Note that 
\begin{equation}\label{Phiasmaxmin}
\T_j(y)=\max_{I\subseteq[p], |I|=j}\min_{i\in I} y_i, \quad j\in[p].
\end{equation}
For $\alpha \geq 0 $, we have \[\T_j(\alpha y)=\max_{I\subseteq[p], |I|=j}\min_{i\in I} \alpha y_i = \alpha\max_{I\subseteq[p], |I|=j}\min_{i\in I} y_i =  \alpha \T_j(y).\] Moreover, $\bT_{\ell}(\alpha y)=\sum_{i=1}^{\ell}\T_i(\alpha y) = \sum_{i=1}^{\ell}\alpha\T_i( y) = \alpha \bT_{\ell}(y)$ for all $\ell \in [p]$. 
\end{enumerate}
\end{proof}

Note that since the functions $\bT_i, \: i \in [p]$ are convex, they are also continuous on $\R^p$. Hence, $\bT$ is also a continuous function.

For two vectors $y , z \in \R^p$, if $\bT(y) \leq \bT(z)$ holds, $y$ is said to be weakly majorized by $z$ (cf. \cite[Def.\ 1.A.2, p.\ 12]{marshall2011inequalities}), denoted by $y\prec_w z$. Equation (15a) in \cite{marshall2011inequalities} states that  $y \leq z$ implies $\bT(y) \leq \bT(z)$.
   The next lemma collects the aforementioned and further    monotonicity properties of $\T$ and $\bT$. 
\begin{lemma} \label{lemma:monotonicity_theta}
Let $\T\colon\R^p\to\R^p$ and $\bT\colon\R^p\to\R^p$  be defined as  in Definition \ref{def:maps_S}. 
Then the following properties hold for  $y , z \in \R^p$
\begin{enumerate}[(a)]
\item $\T(y)=\T(z)$ if and only if  $\bT(y)=\bT(z)$.
\item If  $\T(y) \leq \T(z)$, then $\bT(y) \leq \bT(z)$.
\item If  $\T(y) \lneq \T(z)$, then $\bT(y) \lneq \bT(z)$.
\item If  $\T(y) < \T(z)$, then $\bT(y) < \bT(z)$. 
\item If $y \leq z$,  then $\T(y) \leq \T(z)$, and $\bT(y) \leq \bT(z)$.
\item   If $y \lneq z$, then $\T(y) \lneq \T(z)$, and $\bT(y) \lneq \bT(z)$. 
\item   If $y < z$, then $\T(y) < \T(z)$, and $\bT(y) < \bT(z)$. 
\end{enumerate}
\end{lemma}
\begin{proof}
  \begin{enumerate}[(a)]
  \item   This is a direct consequence of the definition of $\bT$ and of  $\T_1(y)=\bT_{1}(y)$  and  $\T_{\ell}(y)=\bT_{\ell}(y)-\bT_{\ell-1}(y)$ for $\ell\in [p]\setminus \{1\}$, see also \cite[p. 281]{kostreva1999linear}. 
\item 
Clearly, $\T(y) \leq \T(z)$ implies $\bT(y) \leq \bT(z)$, see also \cite[eqn. (11)]{kostreva1999linear} or \cite[Prop.\ 1]{Baatar}.
\item This follows by (a) and (b). 
\item This follows directly from the definition of $\bT_{\ell}(y)$ and $\bT_{\ell}(z)$ which are defined as the sum of the first ${\ell}$ entries of $\T(y)$ and $\T(z)$, respectively. 
\item Recall that by \eqref{Phiasmaxmin} we have 
$ 
\T_j(y)=\max_{I\subseteq[p], |I|=j}\min_{i\in I} y_i$.
For any fixed index set $I\subseteq[p]$, the function $g^I$ defined by $g^I(y):=  \min_{i\in I} y_i$ is {monotonically increasing}, i.e., $y\leq z$ implies $g^I(y)\leq g^I(z)$. Thus, corresponding to all possible index sets with the cardinality $j$ for some $j\in[p]$, we have a finite number of {monotonically increasing} functions. As  the maximum of {monotonically increasing} functions is again {monotonically increasing}, we derive that  $y \leq z$  implies  $\T(y) \leq \T(z)$. The remaining statement follows from (b).
\item 
By (e) we already have $\T(y)\leq \T(z)$ and $\bT(y)\leq \bT(z)$. Since $y\lneq z$, we have 
$\sum_{j=1}^p\Theta_j(y)=\sum_{j=1}^p y_j<\sum_{j=1}^p z_j=\sum_{j=1}^p\Theta_j(z)$ and thus $\T(y)\neq \T(z)$. The remaining statement follows from (c).
\item For $y<z$  we have $\min_{i\in I}y_i<\min_{i\in I} z_i$ for any $I \subseteq [p]$, {$I\not=\emptyset$}. Using \eqref{Phiasmaxmin}, we obtain $\T(y)<\T(z)$. The remaining follows by (d).
\end{enumerate}
\end{proof}

 The next example shows that the reverse implications of (b) - (d) in Lemma \ref{lemma:monotonicity_theta}  do  not hold in general. That is, {$\bT(y) \leq \bT(z)$} does not imply {$\T(y) \leq \T(z)$} in general.

\begin{example}\label{ex:implication1} Consider $y= (2,6,8)^\top, z = (9,8,1)^\top$. We have $\T(y)=(8,6,2)^\top$, $\T(z) = (9,8,1)^\top$ and $\bT(y) = (8, 14, 16)^\top , \ \bT(z) = (9, 17, 18)^\top$. Even though $\bT(y) < \bT(z)$ holds, we have {$\T(y) \nleq \T(z)$}. See also the example in \cite[p.\ 281]{kostreva1999linear}. 
\end{example}

Based on the above calculation rules, we can now  formally state the following important properties of our binary relation, which by Example \ref{ex:add} is not a partial ordering (as defined, for instance, in \cite[Def.\ 1.16]{BookJahn}). 
\begin{lemma}\label{lemma_basics_for_leqe}
  The binary relation $\leqe$ is reflexive,  transitive, and compatible with  positive scalar multiplication.  
\end{lemma}
\begin{proof}
The reflexivity is clear, and also the transitivity follows immediately from the definition of $\leqe$ and the transitivity of the componentwise partial ordering.  
Next, assume there is $\alpha\geq 0$ and $y,z\in\R^p$ with $y\leqe z$. Then $\bT(y)\leq \bT(z)$ and by Lemma \ref{lemma:properties_theta} we derive 
\[\bT(\alpha y)=\alpha \bT(y)\leq \alpha \bT(z)=\bT(\alpha z).\]
\end{proof}

The following results are known in the literature and will be helpful to study the equitable efficiency concept.

\begin{lemma} \label{lemma:norm_nonstrict}
 Let $y,z\in\R^p_+$. If $\bT(y)\leq \bT(z)$, then $\|y\|_2\leq\|z\|_2$. If in addition, $\bT(y)\not=\bT(z)$, or, equivalently, $E(y)\not=E(z)$, then  $\|y\|_2<\|z\|_2$.
\end{lemma}
\begin{proof}
Let $y,z\in\R^p_+$ with 
$\bT(y)\leq \bT(z)$,  
which is referred to in \cite{marshall2011inequalities} as ``$y$ is weakly  majorized by $z$". 
According to \cite[3.A.8, p.87]{marshall2011inequalities} it suffices  to show that the function $\varphi\colon\R^p_{{+}}\to\R$ defined by $x\mapsto \|x\|_2^2$ is increasing and Schur-convex, to obtain that 
$\varphi(y)\leq \varphi(z)$, and thus $\|y\|_2\leq \|z\|_2$. On $\R^p_+$, the norm, hence $\varphi$, are increasing and by \cite[Prop.\ 3.C.1, p. 92]{marshall2011inequalities}, $\varphi$ is also Schur-convex. Moreover, the norm, hence $\varphi$, are even strictly increasing on $\R^p_+$ and by \cite[Prop.\ 3.C.1a, p. 92]{marshall2011inequalities}, $\varphi$ is strictly Schur-convex. 
By using  \cite[3.A.8a, p.87]{marshall2011inequalities}, we obtain the second statement. 
\end{proof}

The following example shows that the non-negativity assumption on $y,z$ is essential in Lemma \ref{lemma:norm_nonstrict}:
\begin{example}
Let $y=(1,-100)^\top$ and $z=(2,-2)^\top$. We have $\bT(y)=(1,-99)^\top$ and $\bT(z)=(2,0)^\top$, but $\|y\|_2=\sqrt{10001}>\sqrt{8}=\|z\|_2.$
\end{example}

In Lemma \ref{lemma:norm_nonstrict}, if we additionally assume $\bT_p(y)=\bT_p(z)$, then we can omit the non-negativity requirement.
\begin{lemma}\label{BaatarProp11}
 Let $y,z\in\R^p$, $\bT(y)\lneq \bT(z)$  and $\bT_p(y)=\bT_p(z)$. Then   $\|y\|_2<\|z\|_2$. 
\end{lemma}

\begin{proof}
Let $y,z\in\R^p$ be such that
\[
 \bT(y)\leq \bT(z)\ ,\   \bT_p(y)=\bT_p(z),
\]
which is called in \cite[Def.\ 1.A.1, p.8]{marshall2011inequalities}  that ``$y$ is  majorized by $z$".
In \cite[Eqn. (5), p.8]{marshall2011inequalities} the authors write $y\prec z$ in that case.
Further, recall that we have, due to $\bT(y)\not=\bT(z)$, by Lemma \ref{lemma:monotonicity_theta} that  $\T(y)\not=\T(z)$ and this implies that $y$ is not a permutation of $z$. According to \cite[Def.\ 3.A.1, p.80]{marshall2011inequalities} it suffices  to show that the function $\varphi\colon\R^p\to\R$ defined by $x\mapsto \|x\|_2^2$ is strictly Schur-convex, to obtain that $\varphi(y)<\varphi(z)$, and thus $\|y\|_2<\|z\|_2$. 
Noting that the square function is strictly convex, we get with \cite[3.C.1.a.(i), p. 92]{marshall2011inequalities} and a properly chosen interval that contains all components of $y$ and $z$, that $\varphi$ is indeed strictly Schur-convex.
\end{proof}

By recalling from Lemma \ref{lemma:monotonicity_theta} that for any two vectors $y,z\in\R^p$, the equality $\bT(y)=\bT(z)$ holds if and only if $\T(y)=\T(z)$, i.e., if and only if the vectors $y$ and $z$ share the same components,  we  also get the following:
\begin{corollary} \label{cor:bT(y)leqbT(z)}
 Let $y,z\in\R^p$, $\bT(y)\leq \bT(z)$  and $\bT_p(y)=\bT_p(z)$. Then   $\|y\|_2\leq\|z\|_2$. 
\end{corollary}

\subsection{Dominated and Dominating Sets}\label{subsect:dominated_set}

Next we give characterizations of the dominated and dominating sets of a given $z \in \R^p$ with respect to the binary relation discussed earlier. These characterizations will be presented in Theorems \ref{theorem:dom_sets} and \ref{theorem:dominating_sets}, respectively.

The next two lemmata are needed for the proof of Theorem \ref{theorem:dom_sets}, which will be key to develop a new scalarization later in Section \ref{sec:scal}. The first lemma provides a characterization for the vectors satisfying the condition in Corollary \ref{cor:bT(y)leqbT(z)}  
and the second one gives a characterization of a weaker condition.

\begin{lemma}\label{lemma:convexhull}
 For $z\in\R^p$, 
 it holds $y\in \conv( E(z))$ if and only if  $\bT(y)\leq \bT(z)$ and   $\bT_p(y)=\bT_p(z)$.  
\end{lemma}
\begin{proof}
Recall that in the book \cite{marshall2011inequalities} the conditions  
$\bT(y)\leq \bT(z)$ and   $\bT_p(y)=\bT_p(z)$
are abbreviated with $y\prec z$. By \cite[Prop. 4.C.1, p. 162]{marshall2011inequalities} this is equivalent to that $y$ lies in the convex hull of the $p!$ permutations of $z$ and with \eqref{eq:modPi} we conclude $y\in \conv( E(z))$.
\end{proof}

\begin{lemma}\cite[5.A.9., p. 177]{marshall2011inequalities}\label{lemma:u_and_v}
For $y,z\in \R^p$, it holds  $\bT(y) \leq \bT(z)$   if and only if there exist $u,v\in\R^p$ with  $y\leq u$, $v\leq z$ and 
\[    \bT(y)\leq \bT(v),\qquad \bT(u)\leq \bT(z),\qquad \bT_p(y)=\bT_p(v) ,\qquad \bT_p(u)=\bT_p(z).\]
\end{lemma}

\begin{proof}
{This statement can be found in \cite[5.A.9., p. 177]{marshall2011inequalities}, however, because it employs different notation, we outline the derivation here for the reader's convenience.}
For $y,z\in \R^p$, we have $\bT(y) \leq \bT(z)$  which is written there as  $y\prec_w z$.  This is again equivalent to the existence of vectors $u,v\in\R^p$ with $y\leq u$, $v\leq z$, $u\prec z$ and $y\prec v$.  The latter two conditions are, in our notation, equivalent to 
$\bT(u)\leq \bT(z)$, $\bT(y)\leq \bT(v)$, $\bT_p(u)=\bT_p(z)$, and $\bT_p(y)=\bT_p(v)$.
\end{proof}

Recall that for a fixed $z\in \R^p$ we have \[ \{y\in\R^p\mid y\leqe z\ \wedge \  z\leqe y\}=\{y\in\R^p\mid \bT(y)=\bT(z)\}=E(z)\]
from the definition of $E(z)$ and \eqref{eq:barthetaequalb}. The next theorem gives a characterization of the set of all $y\in \R^p$ with the requirement $y\leqe (\lneq_e, <_e)\ z$.

\begin{theorem}\label{theorem:dom_sets}
Let $z\in\R^p$.
We have
\begin{enumerate}[(a)]
\item \(\{y\in\R^p\mid y\leqe z \}=\{y\in\R^p\mid \bT(y)\leq \bT(z)\}=\conv(E(z))-\R^p_+\),
\item \(\{y\in\R^p\mid y\lneq_e z\}=\{y\in\R^p\mid \bT(y)\lneq \bT(z)\}=\left(\conv(E(z))-\R^p_+\right)\setminus E(z)\),
\item \(\{y\in\R^p\mid y<_e z \}=\{y\in\R^p\mid \bT(y)< \bT(z)\}= \conv(E(z))-\Int(\R^p_+)\).

\end{enumerate}
\end{theorem}
\begin{proof}  
\begin{enumerate}[(a)]
\item The first equality is the definition of $\leqe$. For the second equality, assume first that $y\in\conv(E(z))-\R^p_+$. Then there is some $z'\in \conv(E(z))$ with $y\leq z'$. By Lemma \ref{lemma:convexhull} we have $\bT(z')\leq \bT(z)$ and by Lemma \ref{lemma:monotonicity_theta} we have $\bT(y)\leq \bT(z')$. Thus $\bT(y)\leq \bT(z)$. Now let $y\in\R^p$ with  $\bT(y)\leq \bT(z)$. By Lemma \ref{lemma:u_and_v}, there exists $u\in\R^p$ with  $y\leq u$ 
and 
\[ \bT(u)\leq \bT(z),\qquad \bT_p(u)=\bT_p(z).\]
Lemma \ref{lemma:convexhull} implies that $u\in \conv(E(z))$. Due to $y\leq u$ we have $y \in \{u\}-\R^p_+ \subseteq \conv(E(z)) -\R^p_+$. 
\item The first equality is the definition of $\lneq_e$. Note that $\{y\in\R^p\mid y\lneq_e z\} = \{y\in\R^p\mid y\leqe z , \  z\not\leqe y\} = \{y\in\R^p\mid y\leqe z \} \setminus \{ y\in\R^p \mid y\leqe z, \ z\leqe y\}$. Then the statement follows by (a), the definition of $E(z)$ and \eqref{eq:barthetaequalb}.
\item 
The first equality is again the definition of $<_e$. For the second equality, assume first that $y\in\conv(E(z))-\Int(\R^p_+)$. Then there is some $z'\in \conv(E(z))$ with $y< z'$. By Lemma \ref{lemma:convexhull} we have $\bT(z')\leq \bT(z)$ and by Lemma \ref{lemma:monotonicity_theta} we have $\bT(y)< \bT(z')$. Thus, $\bT(y)< \bT(z)$. 

{Conversely, let $y\in\R^p$ with $\bT(y)< \bT(z)$. Then}
there exists $r \in \Int(\R^p_+)$ with $\bT(y) +r = \bT(z)$. Let $\gamma := \frac{\min_{i\in [p]}r_i}{p} > 0$ and $\bar r := \gamma e \in \Int(\R^p_+)$. Note that for all $j \in [p]$ we have \begin{align*}
    \bT_j(y + \bar r) = \sum_{i=1}^j (\T_i(y)+\gamma) = \bT_j(y)+ \gamma j \leq \bT_j(y)+ p\gamma \leq \bT_j(y)+ r_j.
\end{align*}
Hence, $\bT(y+\bar r) \leq \bT (y) + r = \bT(z)$. By Lemma \ref{lemma:u_and_v}, there exists $u \in \R^p$ with $y +\bar r \leq u$ and \[\bT(u)\leq \bT(z), \quad \bT_p(u)=\bT_p(z).\]
This implies by Lemma \ref{lemma:convexhull} that $u \in \conv(E(z))$. On the other hand, since $y+\bar r \leq u$ and $\bar r\in \Int(\R^p_+)$, 
 we have $y \in \{u\}-\Int(\R^p_+) \subseteq \conv(E(z)) -\Int(\R^p_+)$. 
\end{enumerate}
 \end{proof}

In Figure \ref{fig:dominatingsets} the sets  $\{y\in\R^p\mid y\leqe z\}$, $\{y\in\R^p\mid y\lneq_e z\}$ and $\{y\in\R^p\mid y <_e z\}$ are illustrated for $p=2$.
\begin{center}
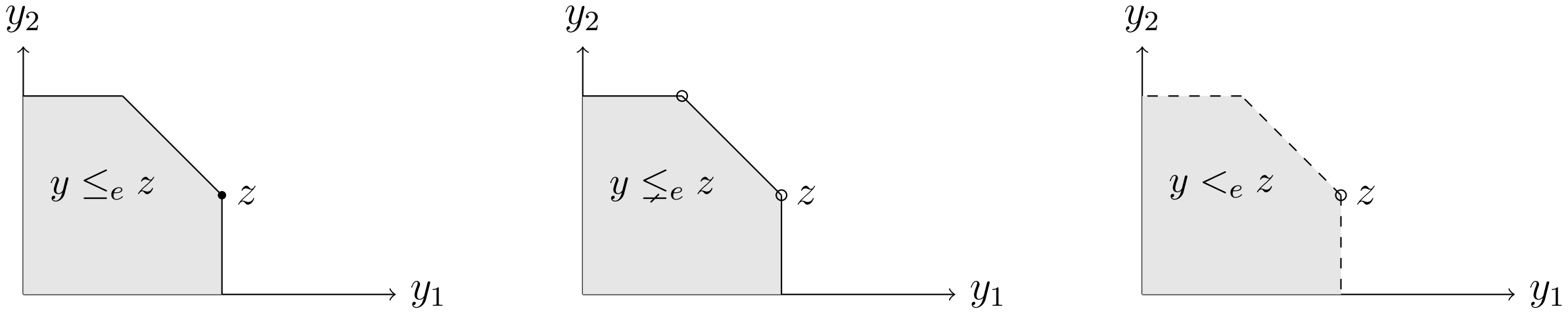
\begin{figure}[h!]
\begin{subfigure}{0.3\textwidth}
\begin{tikzpicture}[scale=0.5]
\draw[->] (0,0) -- (7.5,0) node[right] {$y_1$};
\draw[->] (0,0) -- (0,5) node[above] {$y_2$};

\path[fill=gray!20, even odd rule]
  (0,0) -- (4,0) -- (4,2) -- (2,4)--(0,4)--cycle;
 \draw[] (4,2) -- (4,0);
\draw[] (4,2) -- (2,4);
\draw[] (2,4) -- (0,4);

\filldraw[black] (4,2) circle (2pt)
  node[right] {$z$};

\node at (1.6,2.2) {\small $y\leqe z $};

\end{tikzpicture}
 \caption{$\{y\in\R^p\mid y \leqe z\}$ }
 \end{subfigure}
 \hfill
\begin{subfigure}{0.3\textwidth}
\begin{tikzpicture}[scale=0.5]
\draw[->] (0,0) -- (7.5,0) node[right] {$y_1$};
\draw[->] (0,0) -- (0,5) node[above] {$y_2$};

\path[fill=gray!20, even odd rule]
  (0,0) -- (4,0) -- (4,2) -- (2,4)--(0,4)--cycle;
 
\draw[] (4,2) -- (4,0);
\draw[] (4,2) -- (2,4);
\draw[] (2,4) -- (0,4);

 \draw (4,2) circle (3pt)
      node[right, draw=none, fill=none]{$z$};

 \draw (2,4) circle (3pt)
      node[right, draw=none, fill=none] {$ $};

\node at (1.6,2.2) {\small $y\lneq_e z$};

\end{tikzpicture}
 \caption{$\{y\in\R^p \mid y \lneq_e z\}$ }
 \end{subfigure}
\hfill
 \begin{subfigure}{0.3\textwidth}
\begin{tikzpicture}[scale=0.5]
\draw[->] (0,0) -- (7.5,0) node[right] {$y_1$};
\draw[->] (0,0) -- (0,5) node[above] {$y_2$};

\path[fill=gray!20, even odd rule]
  (0,0) -- (4,0) -- (4,2) -- (2,4)--(0,4)--cycle;
  
\draw[dashed] (4,2) -- (4,0);
\draw[dashed] (4,2) -- (2,4);
\draw[dashed] (2,4) -- (0,4);

\draw (4,2) circle (3pt)
      node[right, draw=none, fill=none]{$z$};

\node at (1.6,2.2) {\small $y<_e z$};
-

\end{tikzpicture}
\caption{$\{y\in\R^p\mid y<_e z\}$ }
 \end{subfigure}

  \caption{Dominating sets based on the equitable ordering relation, $\leqe$, $\lneq_e$, $<_e$ }\label{fig:dominatingsets}
 \end{figure}
\end{center}

Next, in Theorem \ref{theorem:dominating_sets}, we will give a characterization of the set of all $y\in \R^p$ satisfying $z\leqe y$ for a fixed $z\in \R^p$. We will follow steps similar to those in \cite{Baatar} and provide a result which is equivalent to \cite[Theorem 1]{Baatar}, although it is presented in a format  aligned with the discussion here. Note that in the proof given in \cite{Baatar}, one needs to use \cite[Lemma 5.9]{Baatar} instead of \cite[Lemma 5.7]{Baatar} in the second part. 

First, we present two simple observations in the following lemma, in which the cone $K\subseteq \R^p$, defined by $ K:= \{k\in \R^p \mid \forall j\in [p]: \ \sum_{i=1}^j k_i \geq 0\}$, plays an important role, as also considered in \cite{Baatar}. It is easy to observe that $K$ is a pointed closed convex polyhedral cone containing $\R^p_+$.

\begin{lemma} \label{lemma:K_lemma}
Let $y,z\in \R^p$ and $ K= \{k\in \R^p \mid \forall j\in [p]: \ \sum_{i=1}^j k_i \geq 0\}$. \begin{enumerate}[(a)]
\item $\bT (z) \leq \bT (y)$ holds if and only if $\T(y)-\T(z) \in K$.
\item 
For any $y' \in E(y)$, we have $\T(y) - y' \in K$.
\end{enumerate}
\end{lemma}
\begin{proof}
\begin{enumerate}[(a)]
\item We have $\bT_j (y) - \bT_j(z) = \sum_{i=1}^j (\T_i(y) - \T_i(z)) \geq 0$ for all $j\in [p]$ if and only if $\T(y)-\T(z) \in K$ holds.
\item 
For any $j\in [p]$, the value $\sum_{i=1}^j \T_i (y)$ is the sum of the largest $j$ components of the vector $y$. On the other hand, the vector $y'$ is another permutation of the vector $y$. Hence, for any $j\in [p]$, $\sum_{i=1}^j y'_i \leq \sum_{i=1}^j \T_i(y)$ holds.
\end{enumerate}
\end{proof}

\begin{theorem}\label{theorem:dominating_sets}
Let $z\in\R^p$ and $K = \{k\in \R^p \mid \forall j\in [p]: \ \sum_{i=1}^j k_i \geq 0\}$. 
For $\pi \in \Pi_p$, let $I_\pi \in \R^{p\times p}$ be the permutation
matrix such that $(I_\pi y)_i = y_{\pi(i)}$ for all $i\in[p]$ and {any} 
$y\in\R^p$. We have
\[
\{y\in\R^p\mid z\leqe y \}
=\{y\in\R^p\mid \bT(z)\leq \bT(y)\} 
= \bigcup_{\pi\in \Pi_p}
I_\pi^\top\left(\{\T(z)\}+K\right).
\]
\end{theorem}

\begin{proof}
The first equality holds by definition of $\leqe$. Let $y \in \R^p$ be such that $\bT(z) \leq \bT(y)$. By Lemma
\ref{lemma:K_lemma}~(a), there exists $k\in K$ such that
\[\T(y)-\T(z)=k.\]
Let $I_y\in\R^{p\times p}$ be a permutation matrix such that $I_y y=\T(y)$. Then
 $I_y y=\T(z)+k$, 
which implies
$y=I_y^\top\big(\T(z)+k\big)$, 
where we use the fact that $I_y^\top=(I_y)^{-1}$. Since $I_y=I_\pi$
for some $\pi\in\Pi_p$, we obtain
\[y\in I_\pi^\top\left(\{\T(z)\}+K\right).\]

For the reverse inclusion, let
$y\in\bigcup_{\pi\in\Pi_p}
I_\pi^\top\left(\{\T(z)\}+K\right)$.
Then, there exist $\pi\in\Pi_p$ and $k\in K$ such that  $y=I_\pi^\top\big(\T(z)+k\big)$. 
Multiplying this equality by $I_\pi$, we obtain
\[I_\pi y=\T(z)+k.\]
Note that $I_\pi y\in E(y)$. Hence, by Lemma
\ref{lemma:K_lemma}~(b), we have
 $\T(y)-I_\pi y\in K$. 
Thus, there exists $k'\in K$ such that
$\T(y)=I_\pi y+k'$.
Consequently,
\[\T(y)-\T(z)=I_\pi y+k'-\T(z)
=k+k'\in K,
\]
where we use that $K$ is a convex cone and thus
$K+K\subseteq K$. Lemma \ref{lemma:K_lemma}~(a) implies that $\bT(z)\leq\bT(y)$.
\end{proof}

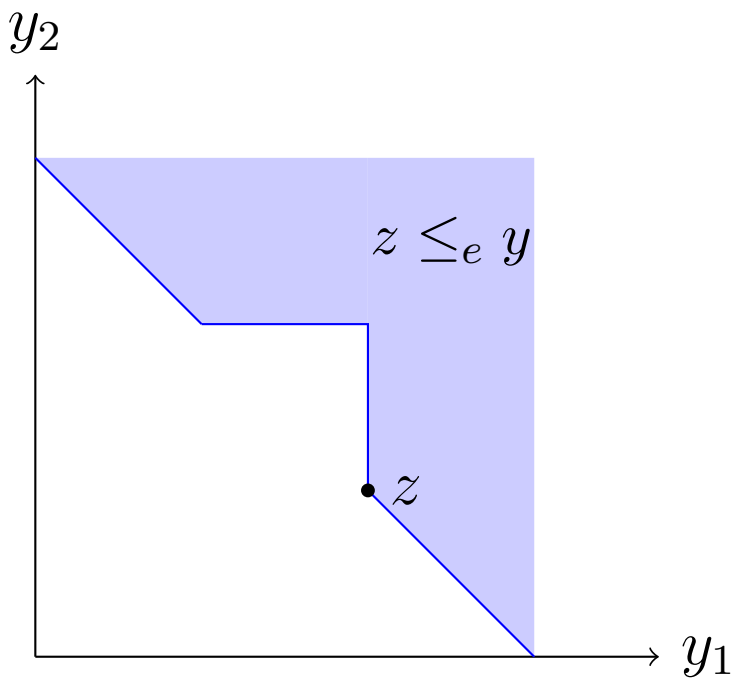
\begin{figure}
\centering
\begin{tikzpicture}[scale=0.55]
\draw[->] (0,0) -- (7.5,0) node[right] {$y_1$};
\draw[->] (0,0) -- (0,7) node[above] {$y_2$};
  \path[fill=blue!20, even odd rule]
  (0,6) -- (2,4) -- (4,4) --(4,6)-- cycle
(6,0) -- (4,2) -- (4,4) -- (6,4)--cycle
(4,4) -- (4,6) -- (6,6) -- (6,4)--cycle;

\draw[blue] (4,2) -- (4,4) --(2,4);
\draw[ blue] (2,4) -- (0,6);
\draw[ blue] (4,2) -- (6,0);

\filldraw[black] (4,2) circle (2pt)
  node[right] {$z$};


\node at (5,5) {\small $z \leqe y$};

\end{tikzpicture}
 \caption{$\{y\in\R^p\mid z \leqe y\}$ }
 \label{fig: eqdomset}
 \end{figure}

Figure \ref{fig: eqdomset} illustrates the set $ \{y\in\R^p\mid z\leqe y \}$ for $p=2$.

\subsection{Principle of Transfers and of Impartiality}\label{sec:principle}

In papers such as \cite{kostreva1999linear, kostreva2004equitable}, the concept of equitability is introduced based on five axioms. The first two are that the preference relation should be reflexive and transitive, which are satisfied for $\leqe$ according to Lemma \ref{lemma_basics_for_leqe}.
The third axiom is related to monotonicity and is defined as follows: 
\begin{definition} 
A binary relation $\preccurlyeq$ on $\R^p$ is strictly (componentwise) monotone if  for any $y\in\R^p$, any $i\in[p]$, and any scalar $\varepsilon>0$  it holds $y-\varepsilon e^{i} \preccurlyeq y$ and    $y \not\preccurlyeq y-\varepsilon e^{i}$, with $e^i$ denoting the $i^{th}$ unit vector.  
\end{definition} 
As $y-\varepsilon e^{i}\lneq y$ for $\varepsilon >0$, it is a direct consequence of Lemma \ref{lemma:monotonicity_theta} that $\leqe$ is strictly monotone. 

The fourth axiom is related to {the property} 
that the distribution of outcomes to specific recipients is irrelevant; only their distribution matters. 
\begin{definition} 
A binary relation $\preccurlyeq$ on $\R^p$ is impartial if for any $y,z \in \R^p$  with $\T(y)=\T(z)$ it holds 
$z\preccurlyeq y$ and $y\preccurlyeq z$.
\end{definition}
Again, due to Lemma  \ref{lemma:monotonicity_theta}(b), this axiom is also satisfied for $\leqe$.
Finally, the fifth axiom describes that a more balanced allocation between the outcomes is preferred, see, for instance, \cite{dalton1920measurement}. 
 
\begin{definition}\cite{kostreva1999linear}\label{def:PD}
A binary relation $\preccurlyeq$ on $\R^p$ satisfies the Pigou-Dalton principle of transfer if, for any $y \in \R^p$, any indices  $i,j \in [p]$ with  $y_i < y_j$, and any $z\in\R^p$ such that $z_{\ell}=y_{\ell}$  for all $\ell\in [p]\setminus\{i,j\}$, $z_{i}=y_{i}+\varepsilon$, $z_{j}=y_{j}-\varepsilon$ for some $\varepsilon>0$ with   $\varepsilon < y_j-y_i$, we have 
$z\preccurlyeq y$ and $y\not\preccurlyeq z$.
A binary relation $\preccurlyeq$ on $\R^p$ satisfies the Pigou-Dalton principle of transfers if, for any $y,z \in \R^p$,  $z\preccurlyeq y$ and $y\not\preccurlyeq z$ whenever $z$ can be obtained from $y$ by a finite {(positive)} number of such transfers. 
\end{definition}

Consider $y\in \R^p$ with $y_i < y_j$ for some $i,j \in [p]$ and define $z$ as a function of $\varepsilon$ as follows: $z_i(\varepsilon):= y_i+\varepsilon$, $z_j(\varepsilon):=y_j-\varepsilon$ and $z_\ell(\varepsilon):= y_\ell$ for $\ell \in [p]\setminus\{i,j\}$. Note that in Definition~\ref{def:PD}, a transfer of almost the amount $y_j-y_i$ is considered to be better. For example, $z=(1.1,2.9)^\top$ is considered to be better than $y=(3,1)^\top$. This is motivated by the fact that this principle is defined in combination with the principle of impartiality, which implies that $(3,1)^\top$ and $(1,3)^\top$ are considered to be equal, and then $z$ is clearly a more fair distribution of the outcomes than $(1,3)^\top$. Moreover note that as $\varepsilon$ converges to $y_j-y_i$, the vector components $z_i(\varepsilon)$ and $z_j(\varepsilon)$ converge to $y_j$ and  $y_i$, respectively; i.e., $z(y_j-y_i)$ is just a permutation of $y$. Allowing for multiple transfers implies, for instance, that $(7.875,5.25,7.875)^\top$ is preferred to $(0,10,11)^\top$. Pigou-Dalton transfers are related to what is called Robin Hood transfers, see \cite[p. 17]{marshall2011inequalities}. There, the transfers are defined slightly differently,  by matrix multiplication and by allowing full transfers, i.e., $\varepsilon\leq y_j-y_i$ instead of strict inequality as in Definition~\ref{def:PD}.

\begin{lemma}The binary relation $\leqe$ satisfies all five axioms from above, i.e., reflexivity, transitivity, strict (componentwise) monotonicity, impartiality, and the Pigou-Dalton principle of transfers. 
 \end{lemma}

\begin{proof} As mentioned above, {reflexivity, transitivity, strict monotonicity and impartiality hold for $\leqe$}, based on Lemmas \ref{lemma_basics_for_leqe} and \ref{lemma:monotonicity_theta}. It remains to show that $\leqe$  satisfies the Pigou-Dalton principle of transfers. We provide a full analytical proof for the Pigou-Dalton principle of transfers. {While studies such as \cite{kostreva1999linear} point to the book \cite{marshall2011inequalities} for this result, a proof is not provided in either work.}

Let $y$ and $z$ be defined as in Definition \ref{def:PD} {(for the principle of transfer)}. 
We need to show that $\bT_\ell (z)\leq \bT_\ell (y)$ for all $\ell\in[p]$ and with strict inequality for at least one $\ell\in[p]$.
Let $\ell\in[p]$ be fixed. %
Let $I\subseteq [p]$ be a subset such that $|I|=\ell$ and
\(
\bT_\ell(z)=\sum_{k\in I} z_k.
\)
Recall that we have \[\bT_\ell(y)= \max_{I'\subseteq [p],\ |I'|=\ell}  \sum_{k\in I'} y_k\]
by \eqref{eq:Phibarasmaxsum}. We distinguish four cases.\\
\textit{Case 1:} $i,j\notin I$.
Then $z_k=y_k$ for all $k\in I$, and therefore
\[\bT_\ell(z)=\sum_{k\in I} z_k=\sum_{k\in I} y_k\leq\bT_\ell(y).
\] 
\textit{Case 2:} $i,j\in I$.
Then
\[\bT_\ell(z)
=\sum_{k\in I} z_k=\sum_{k\in I} y_k+\varepsilon-\varepsilon
=\sum_{k\in I} y_k\leq
\bT_\ell(y).
\]
\textit{Case 3:} $i\in I$ and $j\notin I$.
In this case,
$\bT_\ell(z)=
\sum_{k\in I} z_k
=\sum_{k\in I} y_k+\varepsilon$.
We define a new index set by 
$I'':=(I\setminus\{i\})\cup\{j\}$. Then $|I''|=\ell$, and thus
\[\bT_\ell(y)\geq \sum_{k\in I''} y_k =\sum_{k\in I} y_k-y_i+y_j
>\sum_{k\in I} y_k+\varepsilon
=\bT_\ell(z),
\]
because $\varepsilon<y_j-y_i$. Hence,
$\bT_\ell(z)<\bT_\ell(y)$.
\\
\textit{Case 4:} $j\in I$ and $i\notin I$.
Then
\[\bT_\ell(z)=\sum_{k\in I} z_k=\sum_{k\in I} y_k-\varepsilon
{<}\sum_{k\in I} y_k\leq\bT_\ell(y).
\]
In all four cases we obtain
$\bT_\ell(z)\leq \bT_\ell(y)$.
Since $\ell\in[p]$ was arbitrary, it follows that
$\bT(z)\leq \bT(y)$ componentwise.

It remains to show that the inequality is strict in at least one component.
Assume, to the contrary, that $\bT(z)=\bT(y)$.
This implies that $z$ is a permutation of $y$. However, since $0<\varepsilon<y_j-y_i$,
we have
\[y_i<z_i=y_i+\varepsilon<y_j
\qquad\text{and}\qquad
y_i<z_j=y_j-\varepsilon<y_j.
\]
Thus, one occurrence of $y_i$ and one occurrence of $y_j$ in $y$ are replaced in $z$ by values strictly between $y_i$ and $y_j$. Together with $z_\ell = y_\ell$ for $\ell \in [p]\setminus\{i,j\}$, $z$ cannot be a permutation of $y$. Consequently,
 $\bT(z)\neq \bT(y)$ which yields
 $\bT(z)\lneq\bT(y)$ and thus 
  $z\leqe y$ and $y\not\leqe z$.
  
The principle of transfers then follows from transitivity and the fact that $\bT$ decreases in at least one component at each transfer.
\end{proof}

\begin{remark}
    The binary relation $\leqe$ is not uniquely defined by the five axioms. Another example of a binary relation $\preccurlyeq$ which satisfies all five axioms is for instance defined by $y\preccurlyeq z $ if and only if 
      $\sum_{i=1}^p \bT_i(y) \leq \sum_{i=1}^p \bT_i(z)$, see, for instance, the discussions in \cite{kostreva1999linear,kostreva2004equitable}.
\end{remark}

\section{Multiobjective Problem and Optimality Notions}

In this section, we study the multiobjective optimization problem
\begin{equation}\label{MOP}\tag{MOP}
\min_{x\in S}(f_1(x),\ldots, f_p(x))^\top.
\end{equation}
where $S \subseteq \R^n$ is the feasible set, $f\colon\R^n\to\R^p$, and the image space $\R^p$ is equipped with the binary relation $\leqe$. Such a problem is particularly of interest when evaluating the same criterion (such as costs) across $p$ entities.   Then, for each entity $i\in [p]$, we have the value of the objective function, denoted by $f_i\colon\R^n\to\R$. For each decision $x\in\R^n$ the outcome vector is denoted  by $f(x)\in\R^{p}$, namely, $f(x):=(f_1(x),\ldots, f_p(x))^\top$.

A common way to solve \eqref{MOP} is to rely on the componentwise partial ordering of the image space $\R^p$, which leads to the concept of an efficient solution of \eqref{MOP}, as recalled below in Definition \ref{defn:eff} (a). However, this approach does not account for the principle of impartiality (where the distribution of outcomes to the individual entities is not of interest for a decision) nor the Pigou-Dalton principle of transfers (which favors fairer distributions). The binary relation $\leq_e$ enables us to take those into account, leading to the definition of an equitably efficient solution, see Definition \ref{defn:eff} (b) and \cite[Definition 2.3 and Corollary 2.1]{kostreva1999linear}.

 \begin{definition}\label{defn:eff}
\begin{itemize}
\item[(a)]
We call a feasible point $\bar x\in S$ an  efficient solution and $f(\bar x)$ a nondominated point of \eqref{MOP} if
\begin{equation}\label{eq:efficient}
x\in S,\ f(x)\leq f(\bar x)\ \Rightarrow\  f(x)=f(\bar x)
\end{equation}
holds. We {refer to} the set of efficient solutions {as} the efficient set and the set of nondominated points {as} the nondominated set. 
\item[(b)]
We call a feasible point $\bar x\in S$ an equitably efficient solution and $f(\bar x)$ an equitably nondominated  point of \eqref{MOP} if
\begin{equation}\label{eq:equitable_efficient}
x \in S,\ f(x)\leqe f(\bar x)\ \Rightarrow\ f(\bar x)\leqe f(x)\end{equation}
holds.  We {refer to} the set of equitably efficient solutions {as} the equitably efficient set and the set of equitably nondominated points {as} the equitably  nondominated set. 
\end{itemize}
\end{definition}

Based on Lemma \ref{lemma:equivalence_class} we can write \eqref{eq:equitable_efficient} as
\[x\in S,\ f(x)\leqe f(\bar x)\ \Rightarrow\ \T(f(x))=\T(f(\bar x)) \]
or, equivalently, as 
 \begin{equation}\label{eq:equitable_efficientII}
x\in S,\ \bT (f(x))\leq \bT (f(\bar x))\ \Rightarrow\ \bT(f(x))=\bT( f(\bar  x)).\end{equation}

{So far, in the equitability  literature, the focus has been on the notion of equitably efficient solutions. However, in studies using the standard efficiency notion and the non-negative ordering cone, many results are formulated for the weaker notion of a weakly efficient solution. Although weakly efficient solutions that are not efficient are not so much of interest from a practical perspective, this notion is essential for many theoretical statements. For instance, optimality conditions such as KKT conditions can often only be established for weakly efficient points, and many numerical approaches can only guarantee to deliver weakly efficient solutions. For these reasons, we introduce a corresponding notion of weakly equitably efficient points, which was previously mentioned in the thesis \cite{thesis_weakly}.}

 \begin{definition}\label{defn:weakeff}\begin{itemize}
\item[(a)]
We call a feasible point $\bar x\in S$ a weakly efficient solution and $f(\bar x)$ a weakly nondominated point of \eqref{MOP} if there is no $x\in S$  with $f(x)<  f(\bar x)$.
\item[(b)]
We call a feasible point $\bar x\in S$ a weakly equitably efficient solution and $f(\bar x)$ a weakly equitably nondominated  point of \eqref{MOP} if
there is no $x\in S$ with  $f(x) <_e f(\bar x)$, or equivalently, $  \bT(f(x)) < \bT(f(\bar x))$.
\end{itemize}  
\end{definition}

The following lemma states that we can in fact speak of weaker notions. 

\begin{lemma}\label{lemma:efficient_necessarySP}
Any equitably efficient solution of \eqref{MOP} is a weakly equitably efficient solution of \eqref{MOP} and an efficient solution of  \eqref{MOP}. Any weakly equitably efficient solution of \eqref{MOP} is a weakly efficient solution of \eqref{MOP}.
\end{lemma}

\begin{proof}
The first statement follows from the definition. For the second, assume $\bar x \in S$ is equitably efficient but not an efficient solution of \eqref{MOP}. Then, by Definition \ref{defn:eff},  there exists $x\in S$ with $f(x)\leq f(\bar x)$ with $f(x)\not=f(\bar x)$. By Lemma \ref{lemma:monotonicity_theta}(f) this implies $\bT (f(x))\lneq \bT (f(\bar x))$, a contradiction to \eqref{eq:equitable_efficientII}.
Similarly,  assume $\bar x \in S$ is {a} weakly equitably efficient but not weakly efficient {solution} of \eqref{MOP}. Then, by  Definition~\ref{defn:weakeff},  there exists $x\in S$ with  $f(x)<  f(\bar x)$. By Lemma \ref{lemma:monotonicity_theta}(g) this implies $\bT (f(x))<\bT (f(\bar x))$, a contradiction.
\end{proof}

Example \ref{ex:1} illustrates the concepts over a simple linear multiobjective optimization problem and shows at the same time  that the inverse implications of Lemma \ref{lemma:efficient_necessarySP} are not true in general.

\begin{example}\label{ex:1}
Consider \eqref{MOP} where $S = \conv \{(1,6)^\top, (1.5,2.5)^\top,(2.5,1.5)^\top,(4.5,0)^\top$,
$(8,0)^\top$,
$(8,6)^\top\}$, and $f\colon \R^2\to\R^2$ is given by $f(x)=x$. Figure \ref{fig:ex1} shows the set $S=f(S)$. The set of equitably nondominated points is $\{(2,2)^\top\}$. The set of weakly equitably nondominated points is the line segment between $(1.5,2.5)^\top,(2.5,1.5)^\top$. The point $(4.5,0)^\top$ is nondominated but not equitably nondominated, and the point $(8,0)^\top$ is weakly nondominated but not weakly equitably nondominated.

\begin{figure}[H]
\centering
\begin{tikzpicture}[scale=0.8]
\draw[->] (0,0) -- (9.5,0) node[right] {$y_1$};
\draw[->] (0,0) -- (0,6.5) node[above] {$y_2$};

\path[fill=gray!20, even odd rule]
  (4.5,0) -- (2.5,1.5) -- (1.5,2.5)--(1,6) -- (8,6)--(8,0)--cycle;

\draw[thick] (4.5,0) -- (2.5,1.5) -- (1.5,2.5)--(1,6)--(8,6)--(8,0)--(4.5,0);
\draw[dashed] (0,0) -- (6,6);

\fill (4.5,0) circle (2pt);
\fill (2.5,1.5)  circle (2pt);
\fill (1.5,2.5)  circle (2pt);
\fill (1,6)  circle (2pt);
\fill (8,0)  circle (2pt);
\fill (8,6)  circle (2pt);
\node[above right] at (4.5,0) {$(4.5,0)^\top$};
\node[above right] at (2.5,1.5) {$(2.5,1.5)^\top$ };
\node[above right] at (1.5,2.5) {$(1.5,2.5)^\top$ };
\node[above right] at (1,6) {$(1,6)^\top$ };
\node[above right] at (8,0) {$(8,0)^\top$ };
\node[above right] at (8,6) {$(8,6)^\top$ };
\end{tikzpicture}
\caption{The feasible set $S$ and its image $f(S)$}
\label{fig:ex1}
\end{figure}
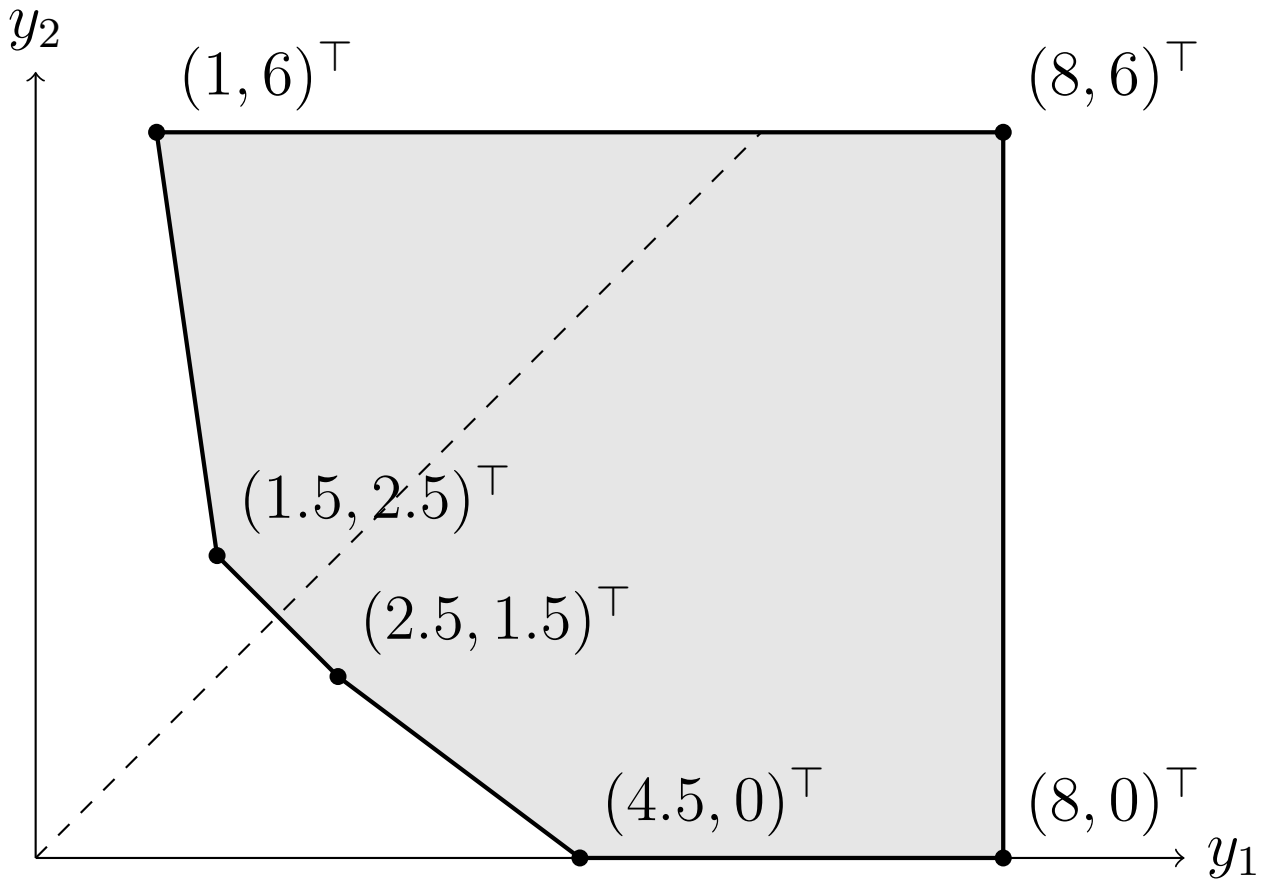
\end{example}

Statement (a) of the following theorem is already well known, see for instance  \cite{kostreva2004equitable}. It is easy to see that the  same statement also holds for the weaker concept of weakly equitably efficient solutions.
\begin{theorem}\label{thm:MOP_theta} The following hold:
\begin{itemize}
    \item[(a)] 
    The set of equitably efficient solutions of  \eqref{MOP} equals the set of efficient solutions of  \eqref{EMOP}.
\begin{equation}\label{EMOP}\tag{MOP-$\bT$}
\min_{x\in S}(\bT_1 (f(x)),\ldots, \bT_p (f(x)))^\top.
\end{equation}
\item[(b)]
The set of weakly equitably efficient solutions of  \eqref{MOP} equals the set of weakly efficient solutions of \eqref{EMOP}.
\end{itemize}
\end{theorem} 
\begin{proof}
(a) is based on  \cite[Cor.\ 1]{kostreva2004equitable}. For (b) note that the point $\bar x$ is  a  weakly equitably efficient solution of \eqref{MOP} if and only if there is no $x\in S$ with  $  \bT(f(x)) < \bT(f(\bar x))$, and thus if and only if  $\bar x$ is  weakly efficient for \eqref{EMOP}. 
\end{proof}

According to Theorem \ref{thm:MOP_theta}, determining equitably efficient solutions corresponds to solving the multiobjective optimization problem \eqref{EMOP} with respect to the componentwise partial ordering.
It is known that if $S$ is compact and $f$ is continuous, then there exists an efficient solution of \eqref{MOP} \cite[Theorem 3.2.9]{sawaragi}. Since $\bT$ is a continuous function, Theorem \ref{thm:MOP_theta} implies that under the same assumptions, there exists an efficient solution of \eqref{EMOP}, hence an equitably efficient solution of \eqref{MOP}.

For solution approaches to multiobjective problems it is of particular interest if the set $\bT(f(S))+\R^p_+$ is convex. In this case, the set $\bT(f(S))$ is called convexlike, and all efficient solutions of \eqref{EMOP} can be found via weighted-sum scalarization. The next lemma shows that $\bT(f(S))$ is convexlike if the problem \eqref{MOP} is convex. Moreover, $\bT(f(S))+\R^p_+$ is a polyhedron if the problem \eqref{MOP} is linear.

\begin{lemma}\label{lemma:imageconvexlike}
\begin{itemize}
\item[(a)] If $S$ is convex and the functions $f_i$, $i\in[p]$ are convex, then  the set $\bT(f(S))+\R^p_+$ is convex.
\item[(b)] If $S$ is a polyhedron and the functions $f_i$, $i\in[p]$ are linear, then the set $\bT(f(S))+\R^p_+$ is a polyhedron.
\end{itemize}
\end{lemma}
\begin{proof}
\begin{itemize}
\item[(a)]
It is sufficient to show that for any $j\in[p]$ the function defined by $x\mapsto \bT_j(f(x))$ is convex. 
Let $x^1,x^2\in S$ and $\lambda\in[0,1]$. Then 
$f(\lambda x^1+(1-\lambda)x^2)\leq\lambda f(x^1)+(1-\lambda)f(x^2)$, and with the monotonicity of $\bT$ by Lemma \ref{lemma:monotonicity_theta} and the convexity of $\bT$ by Lemma \ref{lemma:properties_theta} we get 
\[\bT_j(f(\lambda x^1+(1-\lambda)x^2))\leq \bT_j( \lambda f(x^1)+(1-\lambda)f(x^2))\leq  \lambda \bT_j( f(x^1))+(1-\lambda)\bT_j(f(x^2)).\]
\item[(b)] If $S$ is a polyhedron and the functions $f_i$, $i\in[p]$ are linear, then $f(S)\subseteq \R^p$ is a polyhedron \cite[Theorem 19.3]{rockafellar}. 
To show that $\bT(f(S))+\R^p_+$ is a polyhedron, first note that 
\begin{equation*} \label{eq_bTk_max} \bT_j(f(x))=\max_{I\subseteq[p], |I|=j}\sum_{i\in I} f_i(x). \end{equation*} Then, for any $y\in \R^p$, $j\in [p]$ we have : \begin{equation} \label{eq:order}
y_j \geq \bT_j(f(x)) \iff \forall I\subseteq [p], |I| = j: y_j \geq \sum_{i\in I}f_i(x).
\end{equation}
Now, consider the set $\mathcal{Q}:=\{(x,y,\tilde y) \in \R^n\times \R^p \times \R^p \mid x\in S,\ \tilde y  = f(x), \  y \geq \bT(\tilde y)\}$. Note that $\mathcal{Q}$ is described as intersection of finitely many linear inequalities and equalities since 
\begin{align*}
  \mathcal{Q}= &\{(x,y,\tilde y) \in \R^n\times\R^p \times \R^p \mid x\in S, \ \tilde y = f(x), \ \forall j\in[p],\ \forall I\subseteq [p], |I| = j:\ y_j \geq \sum_{i\in I} \tilde y_i   \}. 
\end{align*}
Hence, it is a polyhedron. Projection of a  polyhedron onto {a subset of its components} is also a polyhedron. This implies \[\{y \in \R^p  \mid {\exists x\in S:\ }
\tilde y = f(x), 
\ y \geq \bT(\tilde y)\} = \bT(f(S))+ \R^p_+\] is a polyhedron. 
\end{itemize}
\end{proof}

Many numerical approaches for multiobjective optimization problems are well-known to  guarantee only weakly (equitably) efficient solutions, while from a practical perspective, only (equitably) efficient solutions are of interest. Thus, we are interested in assumptions that guarantee no weakly equitably efficient solutions exist that are not simultaneously equitably efficient.

\begin{lemma}\label{lem:strictconvex}
If $S$ is convex and the functions $f_i$, $i\in[p]$ are strictly convex, then any weakly equitably efficient solution of \eqref{MOP} is also an equitably efficient solution of   \eqref{MOP}.
\end{lemma}
\begin{proof}
By Theorem \ref{thm:MOP_theta}, it is sufficient to show that each function 
defined by $x\mapsto \bT_j(f(x))$ for $j\in[p]$ is strictly convex on $S$ \cite[Ch.\ 5, Proposition 5.13]{luc}. For that let $j \in[p]$, $x,y\in S$, $x\not=y$ and $\lambda \in (0,1)$. Then, as $f(\lambda x+(1-\lambda)y)<\lambda f(x)+(1-\lambda)f(y)$, Lemma \ref{lemma:properties_theta} implies
\[
\bT_j(f(\lambda x+(1-\lambda)y)) <  \bT_j(\lambda f( x)+(1-\lambda)f(y))
 \leq   \lambda\bT_j(f(x))+(1-\lambda) \bT_j(f(y)) \]
for all $j \in [p]$. 
\end{proof}

It is known for \eqref{MOP} with $p=2$ that if the feasible region is compact and $f$ is continuous, then the set of all nondominated points {is} located in a box. More specifically, if $x^i \in \argmin_{x\in S} f_i(x)$ for $i\in\{1,2\}$, then any nondominated point $y$ satisfies \[f_1(x^1)\leq y_1 \leq f_1(x^2), \quad f_2(x^2)\leq y_2 \leq f_2(x^1).\] We show that a similar box construction is possible also for equitably nondominated points of \eqref{MOP} when $p=2$. We first provide the definitions of a Rawlsian solution and utilitarian solution, cf.~\cite{Elci2026chapter}, which will be used in the construction of such a box.   

\begin{definition} 
A solution $\bar x^R\in S$ is called a Rawlsian solution if
\[
\bar x^R\in
\argmin_{x\in S}\max\{f_1(x),\ldots,f_p(x)\}
=
\argmin_{x\in S}\bT_1(f(x)).
\]
The corresponding image $f(\bar x^R)$ is called a Rawlsian image point.

A point $\bar x^U\in S$ is called a   utilitarian solution if
\[
\bar x^U\in
\argmin_{x\in S}\bigl(f_1(x)+\ldots+f_p(x)\bigr)
=
\argmin_{x\in S}\bT_p(f(x)).
\]
The corresponding image $f(\bar x^U)$ is called a utilitarian image point.
\end{definition}

\begin{lemma}\label{lem:rawlsian_utilitarian_box}
Let $p=2$, let $S\subseteq\R^n$ be nonempty, and let
$f=(f_1,f_2)^\top:S\to\R^2$. Assume that a Rawlsian solution
$\bar x^R\in S$ and a utilitarian solution $\bar x^U\in S$ exist, and set
\[
y^R:=f(\bar x^R)
\qquad\text{and}\qquad
y^U:=f(\bar x^U).
\]
Then every equitably efficient solution $\bar x\in S$ satisfies
\[
\bT_1(y^R)
\leq
\bT_1(f(\bar x))
\leq
\bT_1(y^U)
\quad 
\text{and}
\quad 
\bT_2(y^U)
\leq
\bT_2(f(\bar x))
\leq
\bT_2(y^R).
\]
\end{lemma}

\begin{proof}
Let $\bar x\in S$ be equitably efficient. Since $\bar x^R$ is a Rawlsian solution and $\bar x^U$ is a utilitarian solution, we have \( \bT_1(y^R)\leq
\bT_1(f(\bar x))\)
and
\(\bT_2(y^U)
\leq
\bT_2(f(\bar x)).
\)
If
\(
\bT_1(f(\bar x))>\bT_1(y^U),
\)
then \(
\bT(y^U)
\lneq
\bT(f(\bar x))
\)
implies that $y^U$ equitably dominates
$f(\bar x)$, which contradicts the equitable efficiency of $\bar x$. Analogously, if
\(
\bT_2(f(\bar x))>\bT_2(y^R),
\)
then
$y^R$ equitably dominates
$f(\bar x)$, which is a contradiction. 
\end{proof}

\section{Reformulations of the Equitable Multiobjective Optimization Problem}

By Theorem \ref{thm:MOP_theta}, the set of (weakly) equitably efficient solutions of \eqref{MOP} can be obtained by determining the set of (weakly) efficient solutions of the multiobjective optimization problem \eqref{EMOP}. However, computing efficient solutions of \eqref{EMOP} is not straightforward and requires analytical representations of the functions $\bT_k(\cdot)$, $k \in [p]$. Furthermore, problem \eqref{EMOP} is generally non-differentiable without {an} appropriate reformulation (see the forthcoming Example \ref{ex:nonsmooth}). The following lemma shows that each $\bT_k(\cdot)$ can be represented as the optimal value of a linear optimization problem for every $k\in [p]$. Similar ideas appear in \cite{OGRYCZAK2003, OGRYCZAK200380}, but we provide a specifically short proof of this result here.

\begin{lemma}\label{lemma:reformulation_Theta}
For any $y\in \R^p, k\in[p]$, we have
\begin{equation} \label{eq:bT_k_model}
\bT_k(y) = \min_{\lambda \in \R^p_+, \ \mu \in \R} \{k \mu + e^\top \lambda \mid \mu e + \lambda \geq y\},
\end{equation}
where $e \in \R^p$ is the vector of ones. 
\end{lemma}
\begin{proof}
By definition, $\bT_k(y)$ is the sum of the $k$ largest components of $y$. Hence, it can be written as 
\begin{equation}\label{eq:combinatorial}
\bT_k (y) = \max_{\delta \in \{0,1\}^p} \{ y^\top \delta \mid e^\top \delta = k\},  
\end{equation}
where $\delta \in \{0,1\}^p$ indicates which components form the $k$ largest. The feasible set of the linear relaxation of \eqref{eq:combinatorial} is
\[\left\{\delta\in\R^p \mid e^\top\delta=k,\; 0\leq\delta\leq e\right\},\]
which is a polyhedral set with extreme points being  exactly the binary vectors
$\delta\in\{0,1\}^p$ satisfying $e^\top\delta=k$. Hence, we have
\[ \bT_k(y) = \max_{\delta\in\R^p_+} \left\{ y^\top\delta \mid e^\top\delta=k,\; \delta\leq e \right\}. \] Using strong duality for linear programs, where the dual variables for $e^\top \delta = k$ and $\delta \leq e$ are denoted by $\mu \in \R$ and $\lambda \in \R^p_+$, respectively, we obtain \eqref{eq:bT_k_model}.
\end{proof}
\begin{remark}\label{rem:existence_bTmodel}
For any $y\in \R^p$, $k\in [p]$, there exist $\lambda^k \in \R^p_+, \ \mu^k \in \R$ satisfying 
$\bT_k(y) = k \mu^k + e^\top \lambda^k$ and $ \mu^k e + \lambda^k \geq y$, since \eqref{eq:combinatorial} has an optimal solution, so has the dual formulation of  \eqref{eq:bT_k_model}, and thus, by strong duality, also  \eqref{eq:bT_k_model}.
\end{remark}

Based on the characterization of $\bT_k(\cdot)$  provided in Lemma \ref{lemma:reformulation_Theta}, we now consider the following multiobjective optimization problem{:}
\begin{equation} \label{RFMOP} \min_{\substack{
x \in S,\; z \in \mathbb{R}^p \\
\forall k \in [p]:\; \mu^k \in \mathbb{R},\; \lambda^k \in \mathbb{R}^p_+
} } \{z \mid \forall k \in [p]: \ z_k = k \mu^k + e^\top \lambda^k, \ f(x) - \mu^k e - \lambda^k  \leq 0\} .\tag{RFMOP-$\bT$}\end{equation} 
 This reformulation  appears also in \cite{Ogryczak2007} but without a formal discussion of the relations. 
\begin{remark}\label{rem:RFMOP}
Note that if problem \eqref{MOP} is a linear (convex) multiobjective optimization problem, then \eqref{RFMOP} is also linear (convex). Both problems have the same number of objective functions. However, the number of variables of \eqref{RFMOP} is  $p^2 + 2p + n$, whereas it is $n$ in \eqref{MOP} and \eqref{EMOP}. 
\end{remark}

The next theorem shows that \eqref{RFMOP} is a reformulation of \eqref{EMOP}. Note that the relation between the weakly efficient solutions of both problems has so far not been stated in the literature.

\begin{theorem} \label{lemma:RFweak}
The set of all (weakly) efficient solutions of \eqref{EMOP} and the set of all (weakly) efficient solutions of \eqref{RFMOP} coincide in the following sense: $\bar x \in S$ is a {(weakly)} efficient solution of \eqref{EMOP} if and only if there exist $\bar z \in \R^p, \forall k \in [p]: \bar \mu^k \in \R, \bar \lambda^k \in \R^p_+$ such that $(\bar x, \bar z, (\bar \mu^k)_{k\in[p]}, (\bar \lambda^k)_{k\in[p]})$ is a (weakly) efficient solution of \eqref{RFMOP}.
\end{theorem}

\begin{proof}
We will prove the statement for weakly efficient solutions. The proof for efficient solutions follows similarly.
Let $(\bar x, \bar z, (\bar \mu^k)_{k\in[p]}, (\bar \lambda^k)_{k\in[p]})$ be a weakly efficient solution of \eqref{RFMOP}. From Lemma \ref{lemma:reformulation_Theta} and by feasibility of $(\bar x, \bar z, (\bar \mu^k)_{k\in[p]}, (\bar \lambda^k)_{k\in[p]})$, we have for all $k\in [p]$ \[\bT_k(f(\bar x)) = \min_{\lambda \in \R^p_+, \ \mu \in \R} \{k \mu + e^\top \lambda \mid \mu e + \lambda \geq f(\bar x)\} \leq k \bar \mu^k + e^\top \bar \lambda^k = \bar z_k.\] 
Now, let $\tilde x \in S$ be such that $\bT(f(\tilde x)) < \bT(f(\bar x))$. Then, for all $k \in [p]$, there exist $\tilde \mu^k \in \R, \tilde \lambda^k \in \R^p_+$ with $\tilde \mu^k e + \tilde \lambda^k \geq f(\tilde x)$ such that \[\bT_k(f(\tilde x)) = \min_{\lambda \in \R^p_+, \ \mu \in \R} \{k \mu + e^\top \lambda \mid \mu e + \lambda  \geq f(\tilde x)\} = k \tilde \mu^k + e^\top \tilde \lambda^k < \bT_k(f(\bar x))\leq \bar z_k.\] Let $\tilde z_k := k \tilde \mu^k + e^\top \tilde \lambda^k$ for $k\in [p]$. Then, $(\tilde x, \tilde z, (\tilde \mu^k)_{k\in[p]}, (\tilde \lambda^k)_{k\in[p]})$ is feasible for \eqref{RFMOP} and $\tilde z < \bar z$. This is a contradiction to {the} weak efficiency of 
$(\bar x, \bar z, (\bar \mu^k)_{k\in[p]}, (\bar \lambda^k)_{k\in[p]})$. Hence, there is no $\tilde x \in S$ with $\bT(f(\tilde x)) < \bT(f(\bar x))$ and $\bar x$ is a weakly efficient solution of \eqref{EMOP}.

For the reverse implication, let $\bar x \in S$ be a weakly efficient solution of \eqref{EMOP}. 
From Lemma \ref{lemma:reformulation_Theta}, for all $k\in[p]$, there exist $\bar \mu^k \in \R, \bar \lambda^k \in \R^p_+ $ such that $\bT_k(f(\bar x)) = k\bar \mu^k + e^\top \bar \lambda^k$ and $\bar \mu^k e + \bar \lambda^k \geq f(\bar x)$. Let $\bar z_k := k\bar \mu^k + e^\top \bar \lambda^k$ for $k\in[p]$. We will show that $(\bar x, \bar z, (\bar \mu^k)_{k\in[p]}, (\bar \lambda^k)_{k\in[p]})$ is a weakly efficient solution of \eqref{RFMOP}. Clearly, it is a feasible solution. Let $(\tilde x, \tilde z, (\tilde \mu^k)_{k\in[p]}, (\tilde \lambda^k)_{k\in[p]})$ be also feasible with $\tilde z < \bar z.$ By Lemma \ref{lemma:reformulation_Theta}, for all $k\in[p]$ we have \[\bT_k(f(\tilde x)) \leq k\tilde \mu^k + e^\top \tilde \lambda^k = \tilde z_k < \bar z_k = \bT_k(f(\bar x)), \] which contradicts the fact that $\bar x \in S$ is a weakly efficient solution of \eqref{EMOP}.
\end{proof}
If the feasible set $S$ is convex and the objective functions $f_i$ are strictly convex, then the original problem \eqref{MOP} has no weakly equitably efficient solution which is not equitably efficient, see Lemma \ref{lem:strictconvex}. However, under the same conditions, the reformulated problem \eqref{RFMOP} may have weakly efficient solutions which are not efficient since the objective functions are not strictly convex. Theorem \ref{lemma:RFweak} implies that in this case, the projections of weakly efficient solutions of \eqref{RFMOP} are equitably efficient for \eqref{MOP}.

\section{Scalarizations} \label{sec:scal}
In this section we discuss scalarizations, i.e., reformulations of \eqref{MOP} or \eqref{EMOP} that allow us to find equitably efficient solutions of \eqref{MOP}. Scalarization is one of the most widely used approaches for finding (weakly) efficient solutions in multiobjective optimization problems, and numerous such scalarization methods have been proposed and studied in the literature. 

It is immediate by Theorems \ref{thm:MOP_theta} and \ref{lemma:RFweak} that it is possible to apply well-known  scalarizations to the problem \eqref{RFMOP} for finding (weakly) efficient solutions of \eqref{RFMOP}, hence (weakly) equitably efficient solutions of \eqref{MOP}. From Remark \ref{rem:RFMOP}, we know that if the problem \eqref{MOP} is convex, then the reformulation \eqref{RFMOP} is also a convex multiobjective optimization problem. In this case, by finding optimal solutions of the weighted sum scalarizations of \eqref{RFMOP}, it is possible to generate the set of (weakly) efficient solutions of \eqref{RFMOP} and \eqref{EMOP}, hence (weakly) equitably efficient solutions of \eqref{MOP}. Indeed, this scalarization is studied in \cite{OGRYCZAK2003, OGRYCZAK200380} in the context of linear multiobjective programming, named as ordered weighted averaging (OWA) method \cite{yager1988ordered,ARGYRIS2022}. We refer the interested reader to \cite{CHASSEIN2015} for reformulation models for OWA in linear programming and \cite{CHASSEIN2020} for a discussion on its use on combinatorial optimization problems. OWA has also been used in optimization problems with uncertainty, as in \cite{BAAK2025171,karsu2026equitable}.

If the problem is nonconvex, then not all efficient solutions can be found by solving weighted sum scalarization of \eqref{RFMOP}. However, existing nonlinear scalarizations such as the Pascoletti-Serafini scalarization, can be applied to \eqref{RFMOP}. Recall that the size of the problem \eqref{RFMOP} is larger than that of \eqref{MOP}, see Remark \ref{rem:RFMOP}. Thus we also examine direct applications of the Pascoletti-Serafini scalarization to \eqref{MOP} in Subsection \ref{sec:PS}. 

 In \cite{Shukla}, the authors apply a modified NSGA-II solver, called eNSGA-II, to \eqref{MOP} by using directly the binary relation $\leqe$. They compare the outcome with applying the NBI-method (which   does not   guarantee  finding weakly efficient solutions) and the modified NBI-method (which is comparable to a Pascoletti-Serafini Scalarization) to \eqref{EMOP}, which may be a nondifferentiable problem, as well as to \eqref{RFMOP}, which involves significantly more variables and constraints. Despite being potentially a non-differentiable problem, the authors used the sequential quadratic programming method for solving the single-objective subproblems of \eqref{EMOP}.  
 
The following example shows that ignoring the nondifferentiability in \eqref{EMOP} and solving (a scalarization of) this multiobjective problem by applying   algorithms from smooth optimization may lead to wrong results, as that problem may be non-smooth specifically in the equitably efficient solutions.  

\begin{example}\label{ex:nonsmooth}
Let $S\subseteq\R^2$ be the closed ball around the point $(2,2)^\top$ with radius $1$, and assume $f_1(x)=x_1$ and $f_2(x)=x_2$ for all $x\in S$. Then the only equitably efficient point is $\bar x=(2-1/\sqrt{2},2-1/\sqrt{2})^\top $. For all $x\in S$ we have $\bT_1(x)=x_2$, if $x_1\leq x_2$, and otherwise $\bT_1(x)=x_1$. The directional derivative of $\bT_1$ at $\bar x$ in direction $(1,0)^\top$ is $1$, while the directional derivative in direction $(-1,0)^\top$ is zero, and thus $\bT_1$ is not differentiable in the only equitably efficient point $\bar x$ of \eqref{MOP}.
\end{example}

\subsection{{Two-step  Scalarization Approaches}}
Instead of applying a scalarization to \eqref{EMOP} or \eqref{RFMOP}, the authors in \cite{Baatar} propose a two-step scalarization {for \eqref{MOP}}. We start with presenting this approach. However, this idea has a strong drawback: not all equitably nondominated points of \eqref{MOP} can be found, no matter how the parameters of the scalarizations are chosen. For that reason, we present an improved two-step version which overcomes this issue and keeps the desirable property that any outcome of the second step is 
equitably efficient (and not only weakly equitably efficient). We will also show that, under additional conditions, solving only the second-step problem is sufficient.

In \cite{Baatar}, for some given scalar $u \in \R$ the following scalarized problem is considered for \eqref{MOP}:
\begin{equation}\label{eq:step1Baatar}
\min_{x\in S} \{e^\top f(x) \mid f(x) \leq u e\},
\end{equation}
where $e \in \R^p$ is the vector of ones. It is stated, with reference to \cite{WendellLee1977},  that any minimal solution to \eqref{eq:step1Baatar} for any $u\in \R$ is an efficient solution to \eqref{MOP}.  This is also easy to see by noting that the problem is equivalent to minimizing $e^\top y$ over the set $f(S)\cap \{y\mid y\leq ue\}$, which is the same as minimizing a weighted-sum with positive weights over a section, cf.\ \cite{BookJahn}. 

Conversely, not all nondominated points can necessarily be obtained by solving \eqref{eq:step1Baatar}. Consider an efficient solution $\bar x$ for \eqref{MOP}. Note that for any $u < \max_{i\in[p]}f_i(\bar x)$, $\bar x$ is not feasible for \eqref{eq:step1Baatar}. On the other hand, for $u \geq \max_{i\in[p]}f_i(\bar x)$, $\bar x$ is in general not a minimal solution of \eqref{eq:step1Baatar}. To see that, assume $f(S):=\{(2,5,3)^\top, (1,5,5)^\top\}$. Both points are nondominated but for any $u\geq 5$, solving \eqref{eq:step1Baatar} yields the first point $(2,5,3)^\top$. A similar observation can be done also for equitably nondominated points. Let $f(S):=\{(1,6,2,7)^\top, (2,5,3,7)^\top\}$. Both points are equitably nondominated, but  
for $u\geq7$, solving \eqref{eq:step1Baatar} gives only the first one.

In \cite{Baatar}, after solving \eqref{eq:step1Baatar}, the following second-stage model is considered for the same $u$, where $\bar x^1$ is an optimal solution of \eqref{eq:step1Baatar}:
\begin{equation}\label{eq:step2Baatar} 
\min_{x\in S} \{\|f(x)\|_2^2 \mid f(x) \leq u e,\ e^\top f(x)=e^\top f(\bar x^1)\}.
\end{equation}
The next theorem states that solving \eqref{eq:step2Baatar} guarantees finding an equitably efficient solution for \eqref{MOP}. 
\begin{theorem}\cite[Theorem 4]{Baatar}\label{theo:Baatarscalar}
Let $u\in \R$  and $\bar x^1$ be a minimal solution of \eqref{eq:step1Baatar}. Then any minimal solution $\bar x^2$ of \eqref{eq:step2Baatar} is an equitably efficient solution of \eqref{MOP}.
\end{theorem}

This theorem provides a sufficient condition for an equitably efficient solution, however, the corresponding necessary condition does not hold in general. To see this, assume $f(S)=\{(8,5,4,1)^\top,  (8,6,2,2)^\top\}$. Both points are equitably nondominated. Moreover, for any $u\geq8$, they are both minimal for \eqref{eq:step1Baatar}; hence, feasible for \eqref{eq:step2Baatar}. However, the objective function values for \eqref{eq:step2Baatar} are $106$ and $108$, thus only $(8,5,4,1)^\top$ can be found by solving \eqref{eq:step2Baatar} for $u\geq8$. 

Due to this drawback that only some but not all equitably nondominated points can be found by this two-step-approach, we present here an improved version. We start by studying the following problem as a replacement of \eqref{eq:step1Baatar}, where a feasible solution $x'\in S$ defines  the upper bound:
\begin{equation}\label{Step1PlanB}\tag{WS-P($x'$)}
\begin{array}{rl}
\min\limits_{x, z} & \sum\limits_{i=1}^p f_i(x)\\
\mbox{s.t.}& f(x)\leq z \\
& z\in \conv(E(f(x')))\\
& x\in S.
\end{array}
\end{equation}

Note that the objective function of \eqref{Step1PlanB} is simply $\bT_p {\circ f}$ {and can again be written as $e^\top f(x)$}. The next lemma shows that any minimal solution of it yields at least a weakly equitably efficient solution to \eqref{MOP}. Later, we will provide a second-stage model which will guarantee finding an equitably efficient solution.

\begin{lemma}\label{lemma:scalar1}
Let $x'\in S$ and let $(\tilde x,\tilde z)$ be a minimal solution of \eqref{Step1PlanB}. Then it holds  $\bT(f(\tilde x))\leq \bT(f(x'))$. Moreover, there is no $x\in S$ with $\bT_p(f(x))<\bT_p(f(\tilde x))$ and $\bT(f(x))\leq \bT(f(\tilde x))$. In particular, $\tilde x$ is weakly equitably efficient for \eqref{MOP}. 
\end{lemma}
\begin{proof}
By Theorem \ref{theorem:dom_sets} we have $\{y\in \R^p\mid \bT(y)\leq\bT(f(x'))\}=\conv(E(f(x')))-\R^p_+$.
Thus,
for any $x\in S$, $\bT(f(x))\leq  \bT(f(x'))$ holds if and only if there is some $z\in  \conv(E(f(x')))$ with $f(x)\leq z$. Then, the feasibility of $(\tilde x, \tilde z)$ for \eqref{Step1PlanB} implies $\bT(f(\tilde x))\leq  \bT(f(x'))$.  

Let $x\in S$ be such that $\bT(f(x))\leq \bT(f(\tilde x))$. As we have $\bT(f(x))\leq \bT(f(x'))$ {we obtain} $f(x)\in \conv(E(f(x')))-\R^p_+$. {Thus, there exists $z\in  \conv(E(f(x')))$ with $f(x)\leq z$ and  $(x,z)$} is feasible for \eqref{Step1PlanB}. Minimality of $(\tilde x, \tilde z)$ implies that
\[\sum\limits_{i=1}^p f_i(x) = \bT_p(f(x))\not<\bT_p(f(\tilde x)) = \sum\limits_{i=1}^p f_i(\tilde x).\] 
This also implies that $\tilde x$ is weakly equitably efficient for \eqref{MOP}, as there cannot be any $x\in S$ with $\bT(f(x))<\bT(f(\tilde x))$.
\end{proof}

Let ($\tilde x, \tilde z$) be a minimal solution of \eqref{Step1PlanB}. As a second step, we consider 
\begin{equation}\label{Step2PlanB}\tag{N-P($\tilde x$)}
\begin{array}{rl}
\min\limits_{x,z} & \|f(x)\|_2^2\\
\mbox{s.t.}& f(x)\leq z \\
& z\in\conv(E(f(\tilde x)))\\
& x\in S.
\end{array}
\end{equation}

Note that for any feasible solution $(x,z)$ of \eqref{Step2PlanB}, there exists $z'$ such that  $(x,z')$ is feasible for \eqref{Step1PlanB}. Hence, $x$
satisfies $\sum_{i=1}^p f_i(x)=\sum_{i=1}^p f_i(\tilde x)$. In the second stage we look for such solutions which are closest to the ``diagonal". The following theorem shows that minimal solutions of 
\eqref{Step2PlanB} yield equitably efficient solutions of \eqref{MOP}.

\begin{theorem}
   Let $x'\in S$ and let $(\tilde x,\tilde z)$ be a  minimal solution of \eqref{Step1PlanB}. Then any minimal solution $(\bar x,\bar z)$ of \eqref{Step2PlanB} gives an  equitably efficient solution $\bar x$ of \eqref{MOP}. 
\end{theorem}
\begin{proof} Assume that $\bar x$ is not equitably efficient for \eqref{MOP}. Then there exists $x\in S$ with $\bT(f(x))\lneq \bT(f(\bar x))$. 
As $(\tilde  x,\tilde  z)$ is feasible for \eqref{Step1PlanB} we have $\bT(f(\tilde  x))\leq \bT(f(x'))$. As $(\bar  x,\bar  z)$ is feasible for \eqref{Step2PlanB} we have $\bT(f(\bar  x))\leq \bT(f(\tilde x))$.
Hence, $\bT(f(x))\lneq \bT(f(x'))$ and $\bT(f(x))\lneq \bT(f(\tilde x))$. We obtain, due to the minimality of $(\tilde x,\tilde z)$ for \eqref{Step1PlanB} and the above inequalities that  $\bT_p(f(x))=\bT_p(f(\tilde x))=\bT_p(f(\bar x))$.
 By Lemma \ref{BaatarProp11} this implies $\|f(x)\|_2^2<\|f(\bar x)\|_2^2$. Moreover, since
 $\bT(f(x))\leq\bT(f(\tilde x))$, 
Theorem~\ref{theorem:dom_sets} implies that there exists
$z\in\conv(E(f(\tilde x)))$ such that
$f(x)\leq z$. Thus, $(x,z)$ is feasible for \eqref{Step2PlanB}, which contradicts
the minimality of $(\bar x,\bar z)$ for \eqref{Step2PlanB}.
\end{proof}

Note that with this theorem we have already established a comparable result to that of \cite{Baatar}, recalled in Theorem \ref{theo:Baatarscalar}. However, the strength of our approach is that these scalarizations provide not only sufficient but also necessary conditions: 

\begin{theorem}\label{theo:step2nec}
Let $\bar x\in S$ be equitably efficient for \eqref{MOP} and let $x',\tilde x\in S$ be such that $f(x'),f(\tilde x)\in E(f(\bar x))$. Then, for $\bar z:=f(\bar x)$, $(\bar x, \bar z)$ is a minimal solution of \eqref{Step1PlanB} and \eqref{Step2PlanB}. 
\end{theorem}
\begin{proof}
The existence of such $x', \tilde x \in S$ is obvious, as we can simply take $x'=\tilde x=\bar x$. Since $f(x'),f(\tilde x)\in E(f(\bar x))$, we have
\[\conv(E(f(x')))=\conv(E(f(\tilde x)))
=\conv(E(f(\bar x))).\] 
Then, the feasible sets of the two problems coincide. Moreover, for $\bar z:=f(\bar x)$, the point $(\bar x, \bar z)$ is feasible for both problems.

Let $(x,z)$ be an arbitrary feasible solution for \eqref{Step1PlanB} and \eqref{Step2PlanB}, that is, $x\in S$ and $z\in\conv(E(f(\bar x)))$ such that $f(x)\leq z$. By Theorem \ref{theorem:dom_sets}(a), this implies $f(x)\leqe f(\bar x)$.
Since $\bar x$ is equitably efficient, it must hold $f(\bar x) \leqe f(x)$. By the definition of equitably equivalent vectors, we obtain $f(x)\in E(f(\bar x))$. Hence, $f(x)$ is a permutation of $f(\bar x)$. Consequently,
$\sum_{i=1}^p f_i(x)=\sum_{i=1}^p f_i(\bar x)$
and 
$\|f(x)\|_2^2=\|f(\bar x)\|_2^2$. Since $(x,z)$ is an arbitrary feasible solution that cannot generate a strictly better objective function value, $(\bar x,\bar z)$ is a minimal solution of both problems.
\end{proof}

In general, solving \eqref{Step2PlanB} for an arbitrary feasible $\tilde x \in S$ does not guarantee finding an equitably efficient solution as the following example demonstrates.
\begin{example} \label{ex:N-P_counter}
 Let $p=2$, $f_1, f_2 : \R \to \R$ be functions defined as \(
f_i(x):=x-1, \: i\in\{1,2\},
\) and $S = [-1,0] \subseteq \R$.
Let $\tilde x=0$. Then
$f(\tilde x)=(-1,-1)^\top$
and $\conv(E(f(\tilde x)))=\{(-1,-1)^\top\}$.
Hence, \eqref{Step2PlanB} reduces to
\[
\min_{x\in[-1,0]} 2(x-1)^2,
\]
and its unique minimal solution is $\bar x:=0$. However,
$f(-1)=(-2,-2)^\top<(-1,-1)^\top=f(\bar x)$.
Thus, $\bar x$ is not even  efficient and, in particular, not equitably efficient for \eqref{MOP}.
\end{example}

The issue in Example \ref{ex:N-P_counter} is the negativity of the objective function values. The next theorem states that if all objective function values are {nonnegative}, then such a situation cannot occur. In that case only the second step of our two stage approach needs to be considered.  
 
\begin{theorem}\label{theorem:Step2b_complete}
Assume that \(f(S)\subseteq\R^p_+.\) 
\begin{enumerate}
\item[(a)] Let $\tilde x \in S$ be arbitrary and $(\bar x,\bar z)$ be a minimal solution of \eqref{Step2PlanB}. Then, $\bar x$ is an equitably efficient solution of \eqref{MOP}.
\item[(b)] For every equitably efficient solution $\bar x\in S$, there exists $\bar z\in\R^p$ such that $(\bar x,\bar z)$ is a minimal solution of \eqref{Step2PlanB} for an appropriate choice of $\tilde x$. In particular, one may choose $\tilde x=\bar x$ and $\bar z=f(\bar x)$. More generally, any $\tilde x\in S$ satisfying
$E(f(\tilde x))=E(f(\bar x))$ can be chosen.
\end{enumerate}
\end{theorem}

\begin{proof}
Let $\tilde x\in S$ and let $(\bar x,\bar z)$ be a minimal solution of
\eqref{Step2PlanB}. By feasibility and Theorem \ref{theorem:dom_sets} we have
$\bT(f(\bar x))\leq\bT(f(\tilde x))$. Now assume that $\bar x$ is not equitably efficient for \eqref{MOP}. Then
there exists $x\in S$ such that
$\bT(f(x))\leq\bT(f(\bar x))$ and $E(f(x))\not= E(f(\bar x))$. By transitivity,
$\bT(f(x))\leq\bT(f(\tilde x))$. Thus there exists
$z\in\conv(E(f(\tilde x)))$ such that $f(x)\leq z$ and  $(x,z)$ is feasible for \eqref{Step2PlanB}.
By Lemma \ref{lemma:norm_nonstrict}, as $f(x),f(\bar x)\in\R^p_+$, we get $\|f(x)\|_2^2\leq \|f(\bar x)\|_2^2$, and, as $E(f(x))\not= E(f(\bar x))$, equivalently $\bT(f(x))\not=\bT(f(\bar x))$, we also have 
$\|f(x)\|_2^2<\|f(\bar x)\|_2^2$. This contradicts the minimality of $(\bar x,\bar z)$. Hence, $\bar x$ is equitably efficient for \eqref{MOP}.

The proof of part (b) follows similar steps as the proof of Theorem \ref{theo:step2nec}.
\end{proof}

 \begin{remark} 
The assumption  $f(S)\subseteq\R^p_+$ can easily be guaranteed based on a  shifting of the image set if for all  $i\in[p]$, we have $s_i:=\inf_{x\in S}f_i(x)\in\R$. For that 
define $s:=\min_{i\in[p]}s_i$. Then, replacing $f$  by $\widetilde f$ defined by $\widetilde f(x):=f(x)-se$  guarantees  $\widetilde f(S)\subseteq\R^p_+$. This transformation also preserves the equitable ordering relation, since for any $y,z\in\R^p$ and any $c\in\R$, we   have
\[y\leqe  z \quad\Longleftrightarrow\quad y+ce\leqe  z+ce,\]
as $\bT(y+ce)=\bT(y)+c(1,2,\ldots,p)^\top$.  Thus, the sets of equitably efficient solutions of the original and the shifted problem coincide. 
\end{remark}

 \subsection{Pascoletti-Serafini Scalarization}\label{sec:PS} 
A well-known nonlinear scalarization is the Pascoletti-Serafini scalarization. Under equitability concerns, it can be defined for some point $a\in\R^p$ and a direction $r\in\R^p\setminus\{0\}$ as follows:
\begin{equation}\label{eq:PS}\tag{PS($a,r$)}
\begin{array}{rl}
\min\limits_{t,x} &  t\\
\mbox{s.t.}& f(x) \leq_e a+t\,r\\
& x\in S,\ t\in\R
\end{array}
\end{equation}

The next lemma is a characterization result for \eqref{eq:PS}. We provide the proof, since in the literature, similar results exist only for partial orderings but not for the equitable ordering relation. 
\begin{lemma}\label{lemma:PS_equitable}
Let $a\in\R^p$ and $r\in \R^p\setminus\{0\}$.
\begin{enumerate}
\item[(a)] If $(\bar t,\bar x)$ is a minimal solution of
\eqref{eq:PS}, then $\bar x$ is weakly equitably efficient for \eqref{MOP}.
\item[(b)] Let additionally  $r\in \Int(\R^p_+)$ and let $\bar x\in S$ be   weakly equitably efficient for \eqref{MOP}. Then $(0,\bar x)$ is a minimal solution of \eqref{eq:PS} with  $a=f(\bar x)$.
\item[(c)] Let additionally  $r\in \R^p_+\setminus \{0\}$ and   $\bar x\in S$ be     equitably efficient for \eqref{MOP}. Then $(0,\bar x)$ is a minimal solution of \eqref{eq:PS} with  $a=f(\bar x)$.
\end{enumerate}
\end{lemma}

\begin{proof}
Let $(\bar t,\bar x)$ be a minimal solution of \eqref{eq:PS}.
Assume that $\bar x$ is not weakly equitably efficient for \eqref{MOP}. Then there exists $x\in S$ such that
$\bT(f(x))<\bT(f(\bar x))$. Since $(\bar t,\bar x)$ is feasible for \eqref{eq:PS} and due to the definition of $\leqe$, we have $\bT(f(\bar x))\leq
\bT(a+\bar t r)$.
Hence,
$\bT(f(x))<\bT(a+\bar t r)$.
Since by Lemma \ref{lemma:properties_theta} $\bT$ is continuous,
there exists $\varepsilon>0$ such that
\[\bT(f(x))\leq\bT(a+(\bar t-\varepsilon)r).
\]
Thus, $(\bar t-\varepsilon,x)$ is feasible for \eqref{eq:PS}, which
contradicts the minimality of $\bar t$. Hence, $\bar x$ is weakly equitably efficient.

For (b), let $\bar x$ be weakly equitably efficient and choose  $a=f(\bar x)$. Then $(0,\bar x)$ is feasible. Suppose that there exists a feasible pair $(t,x)$ with $t<0$. Since
$r\in\mbox{int}(\R^p_+)$,
\[a+tr=f(\bar x)+t\,r<f(\bar x).\]
Consequently, due to Lemma \ref{lemma:monotonicity_theta}, 
$\bT(a+tr)<\bT(f(\bar x))$.
Feasibility gives
$\bT(f(x))\leq\bT(a+tr)<\bT(f(\bar x))$,
which contradicts the weak equitable efficiency of $\bar x$. 

For (c), let $\bar x$ be equitably efficient and choose
$a=f(\bar x)$. Then $(0,\bar x)$ is feasible.
Suppose that there exists a feasible pair $(t,x)$ with $t<0$.
Since $r\in\R^p_+\setminus\{0\}$, we have
$a+tr\lneq f(\bar x)$. Consequently, due to
Lemma \ref{lemma:monotonicity_theta},
$\bT(a+tr)\lneq\bT(f(\bar x))$.
Feasibility gives
$\bT(f(x))\leq\bT(a+tr)\lneq\bT(f(\bar x))$,
which contradicts the equitable efficiency of $\bar x$.
\end{proof}


The constraint $f(x) \leq_e a+t\,r$ of \eqref{eq:PS} can equivalently be written as $\bT(f(x)) \leq \bT(a+t\,r)$. If the direction parameter $ r$ is taken as the vector of ones, i.e., $r = e\in\R^p$, this can be simplified by using the fact that $\bT_k(a+t\,e) = \bT_k(a)+t\,k$ holds for all $k\in [p], t\in\R$; equivalently,
\begin{equation}\label{eq:te}
\bT(a+t\,e)=\bT(a)+t\,d^c
\end{equation} holds for all $t\in\R$, where $d^c:=(1,2,\ldots,p)^\top$. 

In that case \eqref{eq:PS} can be stated, by using $\bar a:=\bT(a)$, as

\begin{equation*}
\begin{array}{rl}
\min\limits_{t,x} &  t\\
\mbox{s.t.}&   \bT(f(x))\leq \bar a +t\,d^c\\
& x\in S,\ t\in\R.
\end{array}
\end{equation*}

Using Lemma~\ref{lemma:reformulation_Theta} one can reformulate the inequality $\bT_k(f(x))\leq \bar a_k +t\,k$ similar to the reformulation \eqref{RFMOP}. Indeed, it is not difficult to check that this approach results in applying the classical Pascoletti-Serafini scalarization for multiobjective optimization on the reformulation \eqref{RFMOP}.

An equivalent formulation of \eqref{eq:PS} can be obtained by applying Theorem \ref{theorem:dom_sets}. In particular, the constraint $f(x)\leqe a + tr$ is equivalent to $f(x)\in \conv(E(a+t\,r))-\R^p_+$, which leads to the formulation
 \begin{equation}\label{eq:PS'}\tag{$\widetilde{\rm  PS}$ ($a,r$)}
\begin{array}{rl}
\min\limits_{t,x,{y,}z} &  t\\
\mbox{s.t.}&  f(x) \leq z \\
&z \in \conv(E(y))\\
&y = a+t\,r \\
& x\in S,\ t\in\R.
\end{array}
\end{equation}

\subsection{Representations of the Convex Hull}
\label{sec:convexhull}
The drawback of the problem formulations \eqref{Step1PlanB}, \eqref{Step2PlanB} and \eqref{eq:PS'} is that they include, for some point $y\in \R^p 
$, the convex hull $\conv(E(y))$ and require checking $z\in  \conv(E(y))$. For this reason we briefly discuss possibilities for handling this constraint.

Recall that $E(y)$ is the set of all permutations of $y$, that is, $E(y)=\{z\in\R^p \mid  \T(z)=\T(y)  \}$. 
It is possible to use the definition of the convex hull of finitely many points directly in the formulations. Note that for $p=2$, the condition $z\in  \conv(E(y))$ can simply be reformulated as 
\[z=\lambda (y_1,y_2)^\top +(1-\lambda) (y_2,y_1)^\top \] where $\lambda$ is a newly added optimization variable that needs to satisfy $\lambda\in[0,1]$. Clearly, the formulation is simple and the corresponding constraints are linear for fixed $y$. However, even for $p=3$ there are $6$ possible permutations of $y$, which requires introducing 5 additional variables to describe the convex combinations, along with their corresponding nonnegativity requirements and the upper bound of  $1$ on their sum.

One may also use Carathéodory's theorem on the affine hull of $E(y)$. Since all vectors in $E(y)$ have the same component sum, the affine hull of $E(y)$ has dimension at most $p-1$. Thus, for every $z\in\conv(E(y))$, there exist $q\leq p$ vectors
$y^1,\ldots,y^q\in E(y)$ and coefficients
$\lambda_1,\ldots,\lambda_q\geq0$ with
$\sum_{j=1}^q\lambda_j=1$ such that
\(
z=\sum_{j=1}^q\lambda_j y^j.
\)
Hence, the constraint  $z\in  \conv(E(y))$ can equivalently be replaced   by introducing $p$ scalar variables $\lambda_1,\ldots,\lambda_p$ and
$p$ vector variables $y^1,\ldots,y^p\in\R^p$, together with the constraints
\[ \T(y^1)=\ldots=\T(y^p)=\T(y),
\qquad \lambda_1,\ldots,\lambda_p\geq 0,
\qquad \sum_{j=1}^p \lambda_j=1,
\ \mbox{ 
and }\ z=\sum_{j=1}^p \lambda_j y^j.\]

However, this formulation still includes the nonsmooth function $\T(\cdot)$. One possibility to handle the nonsmooth condition given by $\T(\cdot)$ is to add  nonlinear equalities to the problem according to the following lemma.

\begin{lemma}\label{lemma:permutation_power_sums} 
Let $x,y\in\R^p$. Then  $\T(x)=\T(y)$ if and only if  \[ \sum_{i=1}^p x_i^k = \sum_{i=1}^p y_i^k \qquad\text{for all }k\in[p]. \]
\end{lemma}

\begin{proof}
First, $\T(x)=\T(y)$ holds if and only if $x$ and $y$ have the same coordinates, equivalently, the multisets $\{x_1,\ldots,x_p\}$ and $\{y_1,\ldots,y_p\}$ coincide.
In that case
$\sum_{i=1}^p x_i^k=\sum_{i=1}^p y_i^k$
holds for every $k\in[p]$. The converse implication follows from the Girard-Newton identities, see, for instance,   \cite[Lemma 1]{Murray}.
\end{proof}

According to Lemma \ref{lemma:permutation_power_sums}, the constraint $z\in\conv(E(y))$ can equivalently be replaced by the following constraints after introducing $p$ scalar variables $\lambda_1,\ldots,\lambda_p$ and
$p$ vector variables $y^1,\ldots,y^p\in\R^p$: 
\[
\lambda_j\geq0,\quad j\in[p],
\qquad
\sum_{j=1}^p\lambda_j=1,
\qquad
z=\sum_{j=1}^p\lambda_j y^j,
\]
and
\[
\sum_{i=1}^p (y_i^j)^k
=
\sum_{i=1}^p y_i^k,
\qquad j,k\in[p].
\]

Alternatively, the permutations can be represented explicitly by permutation matrices as follows: 
$z\in\conv(E(y))$ holds if and only if there exist
$\lambda_1,\ldots,\lambda_p\geq0$ with
$\sum_{j=1}^p\lambda_j=1$ and permutation matrices
$P^1,\ldots,P^p\in\{0,1\}^{p\times p}$ such that
\[
z=\sum_{j=1}^p\lambda_j P^j y,
\]
where, for every $j\in[p]$,
$P^j e=e$, $(P^j)^\top e=e$. Note that for this formulation, one needs to add $p +p^3$ variables, where $p^3$ are binary. Moreover, the $p$ equality constraints describing $z$ are nonlinear.

Finally, by employing doubly stochastic matrices instead of permutation matrices, the formulation can be significantly simplified using the following statement which follows from  
\cite[Theorem 4.3.49]{HornJohnson2013}. 
Recall that $z$ is said to be majorized by $y$ if and only if $z \in \conv(E(y))$.
\begin{lemma}\cite[p.10,Theorem 2.A.2,Corollary 2.B.3] {marshall2011inequalities}\label{lemma:doubly_stochastic_representation} Let $y,z\in\R^p$. Then \[ z \in \conv(E(y))\] if and only if there exists a doubly stochastic matrix $D\in\R^{p\times p}$ such that $z=Dy$, i.e.,  \[ z\in\conv(E(y)) \quad\Longleftrightarrow\quad \exists D\in\R^{p\times p}: \quad z=Dy,\quad De=e,\quad D^\top e=e,\quad D\geq 0. \]
\end{lemma}

Using the characterization by doubly stochastic matrices, scalarizations \eqref{Step1PlanB} (resp. \eqref{Step2PlanB}) can be formulated as 
\begin{equation*}
\begin{array}{rl}
\min\limits_{x,D} & \sum_{i=1}^p f_i(x) \text{ (resp. $\|f(x)\|_2^2$)} \\
\mbox{s.t.}& f(x)- Dy\leq 0 \\
& De = e, \ D^\top e = e, \ D\geq 0\\
& x\in S, \ D\in\R^{p\times p},
\end{array}
\end{equation*}
where $y = f(x')$ (resp. $y=f(\tilde x)$). The number of variables is $n + p^2$ and the additional constraints modeling the convex hull are linear. 

Clearly, a similar approach can be applied to the Pascoletti-Serafini scalarization given by \eqref{eq:PS'}. However, since $y\in \R^p$ is a variable, the constraint $f(x) - Dy \leq 0$ has an additional nonlinearity. Nevertheless, this formulation is simplified further if one considers $r = e$. In that case, since $De=e$ holds, we have $Dy = D(a+t\,e) = Da+t\,e$ and the formulation becomes
  \[ 
\begin{array}{rl}
\min\limits_{t,x,D} &  t\\
\mbox{s.t.}&  f(x)- Da-t\,e \leq 0\\
 & De=e,\quad D^\top e=e,\quad D\geq 0\\
&x\in S,\ t\in\R,\  D\in\R^{p\times p}.
\end{array}
\]

\section{Conclusions}
In this paper, we studied equitability from the perspective of multiobjective optimization, providing an analytical framework and proposing new scalarization approaches for finding all equitably efficient solutions. We hope that these results will contribute to the development of more efficient solution methods, particularly for nonlinear multiobjective optimization problems.

Since equitably efficient solutions form a subset of the efficient solutions, one possible, but trivial, approach would be to first approximate the nondominated set, for instance by a finite set of points, and then extract the equitably nondominated points from this set.
However, this is computationally inefficient, as large parts of the nondominated set may be irrelevant for equitable efficiency. Therefore, further research should focus on methods that directly target equitably efficient solutions. In addition to scalarization-based approaches, we also see the need to develop direct algorithms that avoid scalarization, such as enclosure-based methods (specifically for non-convex problems)  and polyhedral-sandwich-based approaches (specifically for convex problems). 

\section*{Declerations}
\noindent\textbf{Data Availability.} No datasets were generated or analysed during the current study.

\bibliography{equitable_lit}

@article{AKBAS2026,
title = {Inclusive electrification in sub-saharan Africa: Cost–equality trade-offs},
journal = {Applied Energy},
volume = {420},
pages = {128111},
year = {2026},
issn = {0306-2619},
doi = {https://doi.org/10.1016/j.apenergy.2026.128111},
author = {Beste Akbaş and Alper Can Yılmaz and Özlem Karsu and Philipp Trotter and Destenie Nock and Ayse Selin Kocaman}
}

@article{ALEM2022,
title = {Revisiting Gini for equitable humanitarian logistics},
journal = {Socio-Economic Planning Sciences},
volume = {82},
pages = {101312},
year = {2022},
issn = {0038-0121},
doi = {https://doi.org/10.1016/j.seps.2022.101312},
author = {Douglas Alem and Aakil M. Caunhye and Alfredo Moreno}
}

@article{ARGYRIS2022,
title = {Fair resource allocation: Using welfare-based dominance constraints},
journal = {European Journal of Operational Research},
volume = {297},
number = {2},
pages = {560-578},
year = {2022},
issn = {0377-2217},
doi = {https://doi.org/10.1016/j.ejor.2021.05.003},
author = {Nikolaos Argyris and Özlem Karsu and Mirel Yavuz}
}

@article{BAAK2025171,
title = {Robust min-max (regret) optimization using ordered weighted averaging},
journal = {European Journal of Operational Research},
volume = {322},
number = {1},
pages = {171-181},
year = {2025},
issn = {0377-2217},
doi = {https://doi.org/10.1016/j.ejor.2024.10.028},
author = {Werner Baak and Marc Goerigk and Adam Kasperski and Paweł Zieliński},
}

@article{Baatar,
title = {Advancing equitability in multiobjective programming},
journal = {Computers \& Mathematics with Applications},
volume = {52},
number = {1},
pages = {225--234},
year = {2006},
author = {D. Baatar and M.M. Wiecek},
doi={https://doi.org/10.1016/j.camwa.2006.08.014}

}

@book{boyd2004convex,
  title={Convex optimization},
  author={Boyd, Stephen P. and Vandenberghe, Lieven},
  year={2004},
  publisher={Cambridge university press}
}

@article{CHASSEIN2015,
title = {Alternative formulations for the ordered weighted averaging objective},
journal = {Information Processing Letters},
volume = {115},
number = {6},
pages = {604-608},
year = {2015},
issn = {0020-0190},
doi = {https://doi.org/10.1016/j.ipl.2015.02.008},
author = {André Chassein and Marc Goerigk},
}

@article{CHASSEIN2020,
title = {Approximating combinatorial optimization problems with the ordered weighted averaging criterion},
journal = {European Journal of Operational Research},
volume = {286},
number = {3},
pages = {828-838},
year = {2020},
issn = {0377-2217},
doi = {https://doi.org/10.1016/j.ejor.2020.04.018},
author = {André Chassein and Marc Goerigk and Adam Kasperski and Paweł Zieliński},
}

@article{dalton1920measurement,
  title={The measurement of the inequality of incomes},
  author={Dalton, Hugh},
  journal={The Economic Journal},
  volume={30},
  number={119},
  pages={348--361},
  year={1920},
  doi={https://doi.org/10.2307/2223525},
  publisher={Oxford University Press Oxford, UK}
}

@article{DONMEZ2022,
title = {Fair allocation of personal protective equipment to health centers during early phases of a pandemic},
journal = {Computers \& Operations Research},
volume = {141},
pages = {105690},
year = {2022},
issn = {0305-0548},
doi = {https://doi.org/10.1016/j.cor.2021.105690},
author = {Zehranaz Dönmez and Serkan Turhan and Özlem Karsu and Bahar Y. Kara and Oya Karaşan}
}

@incollection{Elci2026chapter,
author="El{\c{c}}i, {\"O}zg{\"u}n
and Hooker, John
and Zhang, Peter",
title="Utilitarian and Maximin Criteria",
bookTitle="The Structure of Fair Solutions: Achieving Fairness in an Optimization Model",
year="2026",
publisher="Springer Nature Switzerland",
address="Cham",
pages="23--26",
isbn="978-3-031-82190-5",
doi="10.1007/978-3-031-82190-5_5",
url="https://doi.org/10.1007/978-3-031-82190-5_5"
}

@article{elmachtoub2026fair,
  title={Fair fares for vehicle sharing systems},
  author={Elmachtoub, Adam N and Kim, Hyemi},
  journal={Operations Research},
  year={2026},
  publisher={INFORMS},
  doi={https://doi.org/10.1287/opre.2024.1043}
  
}

@article{gao2024noise,
  title={Noise-aware and equitable urban air traffic management: An optimization approach},
  author={Gao, Zhenyu and Yu, Yue and Wei, Qinshuang and Topcu, Ufuk and Clarke, John-Paul},
  journal={Transportation Research Part C: Emerging Technologies},
  volume={165},
  pages={104740},
  year={2024},
  doi={10.1016/j.trc.2024.104740},
  publisher={Elsevier}
}

@book{BookJahn,
  author    = {Johannes Jahn},
  title     = {Vector Optimization: Theory, Applications, and Extensions},
  publisher = {Springer Science \& Business Media},
  year      = {2011},
  edition   = {2},
  address   = {Berlin / Heidelberg},
  isbn      = {978-3-642-17005-8},
}

@book{HornJohnson2013,
  author    = {Roger A. Horn and Charles R. Johnson},
  title     = {Matrix Analysis},
  edition   = {2},
  publisher = {Cambridge University Press},
  address   = {Cambridge},
  year      = {2013}
}

@incollection{Gul2026,
author="Gul, Serhat
and Karsu, {\"O}zlem",
title="Fairness in Chemotherapy Scheduling",
booktitle="Chemotherapy Appointment Scheduling: Addressing Uncertainty and Fairness",
year="2026",
publisher="Springer Nature Switzerland",
address="Cham",
pages="39--56",
isbn="978-3-032-11552-2",
doi={10.1007/978-3-032-11552-2_4},
}

@article{Kaliszewski2026,
  author  = {Kaliszewski, Ignacy},
  title   = {Convex Cones, Assessment Functions, Balanced Attributes},
  journal = {Journal of Optimization Theory and Applications},
  volume  = {208},
  pages   = {109},
  year    = {2026},
  doi     = {10.1007/s10957-025-02900-4}
}

@article{karsu2026equitable,
  title={Equitable allocations in risk-averse settings},
  author={Karsu, {\"O}zlem and Ekiz, Bark{\i}n},
  journal={Annals of Operations Research},
  pages={1--32},
  year={2026},
  publisher={Springer},
  doi= {10.1007/s10479-026-07353-0}
}

@article{kostreva1999linear,
  title={Linear optimization with multiple equitable criteria},
  author={Kostreva, Michael M and Ogryczak, W{\l}odzimierz},
  journal={RAIRO-Operations Research-Recherche Op{\'e}rationnelle},
  volume={33},
  number={3},
  pages={275--297},
  year={1999},
  doi={https://doi.org/10.1051/ro:1999112}
}

@article{kostreva2004equitable,
  title={Equitable aggregations and multiple criteria analysis},
  author={Kostreva, Michael M. and Ogryczak, W{\l}odzimierz and Wierzbicki, Adam},
  journal={European Journal of Operational Research},
  volume={158},
  number={2},
  pages={362--377},
  year={2004},
  publisher={Elsevier},
  doi = {https://doi.org/10.1016/j.ejor.2003.06.010}
}

@book{luc,
	Author = {Luc, Dinh The},
	Publisher = {Springer Verlag},
	Series = {Lecture Notes in Economics and Mathematical Systems},
	Title = {Theory of Vector Optimization},
	Volume = {319},
	Year = {1989}}

@article{marshall2011inequalities,
  title={Inequalities: theory of majorization and its applications, 2nd edition},
  author={Marshall, Albert W. and Olkin, Ingram and Arnold, Barry C.},
  year={2011},
    publisher={Springer},
doi={https://doi.org/10.1007/978-0-387-68276-1}
}

@article{MUT2011,
title = {Generalized equitable preference in multiobjective programming},
journal = {European Journal of Operational Research},
volume = {212},
number = {3},
pages = {535-551},
year = {2011},
issn = {0377-2217},
doi = {https://doi.org/10.1016/j.ejor.2011.02.005},
author = {Murat Mut and Margaret M. Wiecek},
}

@mastersthesis{BA_St,
    title ={Equitability in Multiobjective
            Optimization},
    author ={Jakob Steinbr\"uck}, 
    type={Bachelor's Thesis},
    school={TU Ilmenau},
    year ={2025}
}

@article{OGRYCZAK2003,
title = {Minimizing the sum of the k largest functions in linear time},
journal = {Information Processing Letters},
volume = {85},
number = {3},
pages = {117-122},
year = {2003},
issn = {0020-0190},
doi = {https://doi.org/10.1016/S0020-0190(02)00370-8},
author = {Wlodzimierz Ogryczak and Arie Tamir},
}

@article{Ogryczak2007,
  author  = {W{\l}odzimierz Ogryczak},
  title   = {Multicriteria models for fair resource allocation},
  journal = {Control and Cybernetics},
  volume  = {36},
  number  = {2},
  pages   = {303--332},
  year    = {2007}
}

@article{OGRYCZAK200380,
title = {On solving linear programs with the ordered weighted averaging objective},
journal = {European Journal of Operational Research},
volume = {148},
number = {1},
pages = {80-91},
year = {2003},
issn = {0377-2217},
doi = {https://doi.org/10.1016/S0377-2217(02)00399-5},
author = {Włodzimierz Ogryczak and Tomasz Śliwiński},

}

@book{rockafellar,
  title={Convex analysis},
  author={Rockafellar, R. Tyrrell},
  year={1970},
  publisher={Princeton university press}
}

@book{sawaragi,
  title={Theory of multiobjective optimization},
  author={Sawaragi, Yoshikazu and Nakayama, Hirotaka and Tanino, Tetsuzo},
  volume={176},
  year={1985},
  publisher={Elsevier}
}

@InProceedings{Shukla,
author="Shukla, Pradyumn Kumar
and Hirsch, Christian
and Schmeck, Hartmut",
editor="Schaefer, Robert
and Cotta, Carlos
and Ko{\l}odziej, Joanna
and Rudolph, G{\"u}nter",
title="In Search of Equitable Solutions Using Multi-objective Evolutionary Algorithms",
booktitle="Parallel Problem Solving from Nature, PPSN XI",
year="2010",
publisher="Springer Berlin Heidelberg",
address="Berlin, Heidelberg",
pages="687--696",
isbn="978-3-642-15844-5",
doi={https://doi.org/10.1007/978-3-642-15844-5_69}
}

@mastersthesis{thesis_weakly,
  author = {Seyit Uluta{\c{s}}},
  title  = {Finding All Equitably Non-dominated Points of Multiobjective Integer Programming Problems},
  school = {Bilkent University},
  year   = {2023},
  type   = {{M.S.} Thesis},
  url    = {https://hdl.handle.net/11693/113876}
}

@article{WendellLee1977,
  author  = {Richard E. Wendell and David N. Lee},
  title   = {Efficiency in multiple objective optimization problems},
  journal = {Mathematical Programming},
  volume  = {12},
  number  = {3},
  pages   = {406--414},
  year    = {1977},
  doi     = {10.1007/BF01593807},
}

@article{xinying2023guide,
  title={A guide to formulating fairness in an optimization model},
  author={Xinying Chen, Violet and Hooker, John N},
  journal={Annals of Operations Research},
  volume={326},
  number={1},
  pages={581--619},
  year={2023},
  doi={https://doi.org/10.1007/s10479-023-05264-y},
  publisher={Springer}
}

@article{yager1988ordered,
  title={On ordered weighted averaging aggregation operators in multicriteria decisionmaking},
  author={Yager, Ronald R.},
  journal={IEEE Transactions on systems, Man, and Cybernetics},
  volume={18},
  number={1},
  pages={183--190},
  year={1988},
  publisher={IEEE}, 
  doi={10.1109/21.87068}
}

@article{Murray,
title = {A solution to Brauer's Problem 14},
journal = {Journal of Algebra},
volume = {621},
pages = {87-91},
year = {2023},
issn = {0021-8693},
doi = {https://doi.org/10.1016/j.jalgebra.2023.01.016},
author = {John Murray and Benjamin Sambale},
}
\bibliographystyle{plainurl} 

\end{document}